\documentclass[3p,11pt]{elsarticle}
\usepackage{amsmath}
\usepackage{graphicx}
\usepackage{caption} 
\usepackage{wrapfig}
\usepackage{color,soul}
\usepackage{enumitem}
\usepackage{subcaption}
\usepackage{comment}
\usepackage{amsmath}
\usepackage{times}
\usepackage{amssymb}
\usepackage{array}
\usepackage{yhmath}
\usepackage{latexsym}
\usepackage{amsthm}
\usepackage{amsfonts}
\usepackage{nomencl}
\usepackage[table]{xcolor}
\usepackage{lineno}

\makenomenclature
\usepackage{hyperref}
\usepackage{array,tabularx}
\usepackage{scalerel,stackengine}
\usepackage{graphics}
\usepackage[english]{babel}
\allowdisplaybreaks
\newtheorem{theorem}{Theorem}[section]
\newtheorem{corollary}{Corollary}[theorem]
\newtheorem{lemma}[theorem]{Lemma}

\newtheorem{remark}{Remark}[section]

\stackMath
\numberwithin{equation}{section}
\date{}
\usepackage[utf8]{inputenc}

\begin{document}
\begin{frontmatter} 
\title{Global structure of two-dimensional rotational supersonic flows in a diverging duct \tnoteref{mytitlenote}} 
\author[1]{Anamika Pandey}
\author[1]{T. Raja Sekhar}
\address[1]{Department of Mathematics, Indian Institute of Technology Kharagpur, Kharagpur, West Bengal, India} 
\cortext[mycorrespondingauthor]{Corresponding author} 
\ead{trajasekhar@maths.iitkgp.ac.in} 

\begin{abstract}
We study the global behavior of two-dimensional steady supersonic flows in a semi-infinite divergent duct, described by the full Euler equations with a general equation of state satisfying suitable structural conditions. The flow is allowed to be both nonisentropic and rotational, with prescribed incoming data that are sufficiently small perturbations of a uniform supersonic state at the duct entrance and slip boundary conditions along the walls. Unlike the polytropic setting, the general thermodynamic framework introduces additional state-dependent terms into the characteristic equations, making the derivation of uniform estimates particularly challenging near vacuum. We address this difficulty by developing characteristic decompositions that account for the thermodynamic structure of the equation of state. These decompositions yield uniform a priori estimates for the first-order derivatives of the flow variables and enable the construction of a global continuous, piecewise smooth supersonic solution throughout the duct. We also derive a sufficient criterion for the formation of vacuum. Moreover, we characterize the geometry of the resulting gas-vacuum configuration, proving that any vacuum region is attached to a duct wall and that its interface with the gas is necessarily straight.
\end{abstract}

\end{frontmatter}

\section{Introduction}\label{Introduction}


The mathematical analysis of jet flows governed by the compressible Euler equations presents several significant challenges due to the nonlinear and mixed-type nature of the governing system and the intricate wave structures that may arise in the flow. A fundamental difficulty is associated with the propagation and interaction of characteristic waves, whose directions and strengths depend on the local flow variables and may change considerably throughout the domain. In particular, the interaction of compression and expansion waves can produce complicated flow configurations and may affect the regularity of the solution. Consequently, understanding the characteristic structure of the governing equations and establishing appropriate estimates along the characteristic curves are essential for analyzing the qualitative behavior of the flow. The situation becomes even more delicate in regions where the gas density decreases towards zero, since the sound speed may also approach zero, leading to a degeneracy in the hyperbolic structure of the Euler system. Moreover, the interaction between the flow field and the boundary conditions can influence the geometry of the solution and its behavior near the walls of the domain. These features make the derivation of uniform a priori estimates particularly important, especially when the analysis concerns the existence and continuation of solutions over an unbounded spatial region. Thus, a rigorous study of supersonic jet flows requires not only a detailed understanding of the underlying characteristic geometry but also suitable analytical techniques to control nonlinear wave interactions and maintain the required regularity of the solution.

The seminal work of Courant and Friedrichs \cite{Courant1948} on two-dimensional nozzle-jet flows attracted considerable attention and laid the foundation for subsequent mathematical investigations in this direction. Since then, considerable efforts have been devoted to understanding the structure and global behavior of supersonic flows in nozzle and duct configurations. In particular, Chen and Qu \cite{chen2010} studied the interaction of rarefaction waves arising in a supersonic jet and established the existence of classical solutions in the relevant wave interaction regions under suitable assumptions. Their subsequent investigations \cite{chen2014} addressed the interaction of rarefaction waves and vacuum in convex ducts, providing further insight into the formation and structure of vacuum regions in supersonic flows.  A similar approach was later applied to relativistic Euler flows in convex ducts in \cite{Luan2018}. A comparable global existence result was established by Wang and Xin in \cite{MR3390148} using potential-stream coordinates. The global existence of supersonic flows in two-dimensional semi-infinite divergent nozzles has also been investigated in several works \cite{genglai2020, Lai2021, MR4214060, Gao2025}. For further studies on multidimensional steady supersonic flows, we refer to \cite{MR3958770, Xiaomin2026, Lai2023, laigeng226}. The mathematical theory of subsonic jet flows from two-dimensional nozzles has also been developed; see, for instance, \cite{Cwang2019, wang2022, wang2025, Yuanyuan2024, zhang2026} and the references cited therein.

The method of characteristic decomposition has become an important analytical tool in the study of multidimensional compressible flows, particularly for deriving a priori estimates and investigating the interaction of nonlinear waves. The method was first employed to analyze simple wave structures in the two-dimensional Euler equations of gas dynamics \cite{simplewave2006}. Its applications have since extended to a broader range of problems involving multidimensional wave interactions, transonic flows and free-boundary phenomena \cite{Jchen2025, Rahul3, Pandey3, Mzafar2026, Mzafar2023}. The underlying idea is to decompose the governing equations along their characteristic directions and derive suitable relations for the directional derivatives of the flow variables. Such relations provide a useful framework for controlling the first-order derivatives and establishing uniform estimates, even in the presence of complicated wave interactions. In certain classes of steady flow problems, a hodograph transformation can also be employed to simplify the governing equations by interchanging dependent and independent variables \cite{Rahul3, 2024rahul}. However, for the present problem, the non-isentropic and rotational nature of the flow, together with the general dependence of pressure on the specific volume and entropy, limits the direct applicability of the hodograph transformation to our problem. Related investigations of the compressible Euler equations and other nonlinear hyperbolic systems have also explored a variety of Riemann problems and associated wave phenomena; see, for instance, \cite{MR4275747, Pandey1, Pandey2}.

The two-dimensional steady full Euler equations for compressible flows can be expressed as follows \cite{Courant1948}:
\begin{equation}\label{Euler1}
\begin{split}
    &\frac{\partial(\rho u) }{\partial x}+\frac{\partial (\rho v)}{\partial y}=0,\\
    &\frac{\partial(\rho u^2+p) }{\partial x}+\frac{\partial (\rho uv)}{\partial y}=0,\\
    &\frac{\partial(\rho uv) }{\partial x}+\frac{\partial (\rho v^2+p)}{\partial y}=0,\\
    &\frac{\partial(\rho uE+up) }{\partial x}+\frac{\partial (\rho vE+vp)}{\partial y}=0,\; (x,y) \in \mathbb{R}^2,
\end{split}
\end{equation}
where \(u\) and \(v\) denote the velocity components in the \(x\)- and \(y\)-directions, respectively, \(\rho>0\) is the density, \(p=p(\tau,s)\) denotes the pressure, \(s\) is the
entropy and \(\tau=1/\rho\) represents the specific volume. Here, \(E=\frac{1}{2}(u^2+v^2)+e(\tau,s)\) denotes the total energy per unit mass, with \(e\) representing the specific internal energy.

We assume that the thermodynamic variables satisfy the Gibbs relation
\begin{equation}\label{Gibbs}
    de=T\,ds-p\,d\tau,
\end{equation}
where $T=T(\tau,s)>0$ denotes the absolute temperature.

In the present work, we consider \eqref{Euler1} with a general equation of state of the form \(p=p(\tau,s)\). Such a formulation allows us to investigate the flow behavior beyond the framework of a particular gas model and to account for a broader range of thermodynamic descriptions. To ensure the hyperbolicity of the governing system and to obtain the required structural properties of the characteristic fields, we impose suitable conditions on the pressure. For fixed $\tau_0>0$ and $s_0>0$, we consider the thermodynamic domain $\mathcal D=[\tau_0/2,\infty)\times[s_0/2,2s_0]$. Throughout the article, the pressure law $p\in C^4(\mathcal D)$ is assumed to satisfy
\begin{equation}\label{pressure_conditions}
    p_\tau(\tau, s)<0,\qquad p_{\tau\tau}(\tau, s)>0,\qquad \kappa(\tau, s)>0, \qquad
    \kappa_\tau(\tau, s)\geq 0,
    \quad (\tau, s)\in \mathcal D,
\end{equation}
where
\[
\kappa(\tau,s)=
\frac{-2p_\tau(\tau,s)}
{2p_\tau(\tau,s)+\tau p_{\tau\tau}(\tau,s)}.
\]
Moreover, we require
\begin{equation}\label{kappa_condition}
\begin{gathered}
    1<\kappa_m:=\inf_{\mathcal D}\kappa
    \leq\kappa_M:=\sup_{\mathcal D}\kappa,\\
    \kappa_M-\kappa_m+
    \sup_{\mathcal D}|\tau\kappa_\tau|<\frac12,\\
    \sup_{\mathcal D}\left(
    |\kappa_s|+
    \left|\frac{p_s}{\tau p_\tau}\right|+
    \left|\frac{p_{\tau s}}{p_\tau}\right|
    \right)<\infty.
\end{gathered}
\end{equation}
Finally, as $\tau\to\infty$, we assume that $p\to0$ and $\tau^2p_\tau\to0$ uniformly with 
respect to $s\in[s_0/2,2s_0]$. These assumptions provide the structural framework needed for our subsequent characteristic analysis.
\begin{figure}
    \centering
    \includegraphics[width=0.7\linewidth]{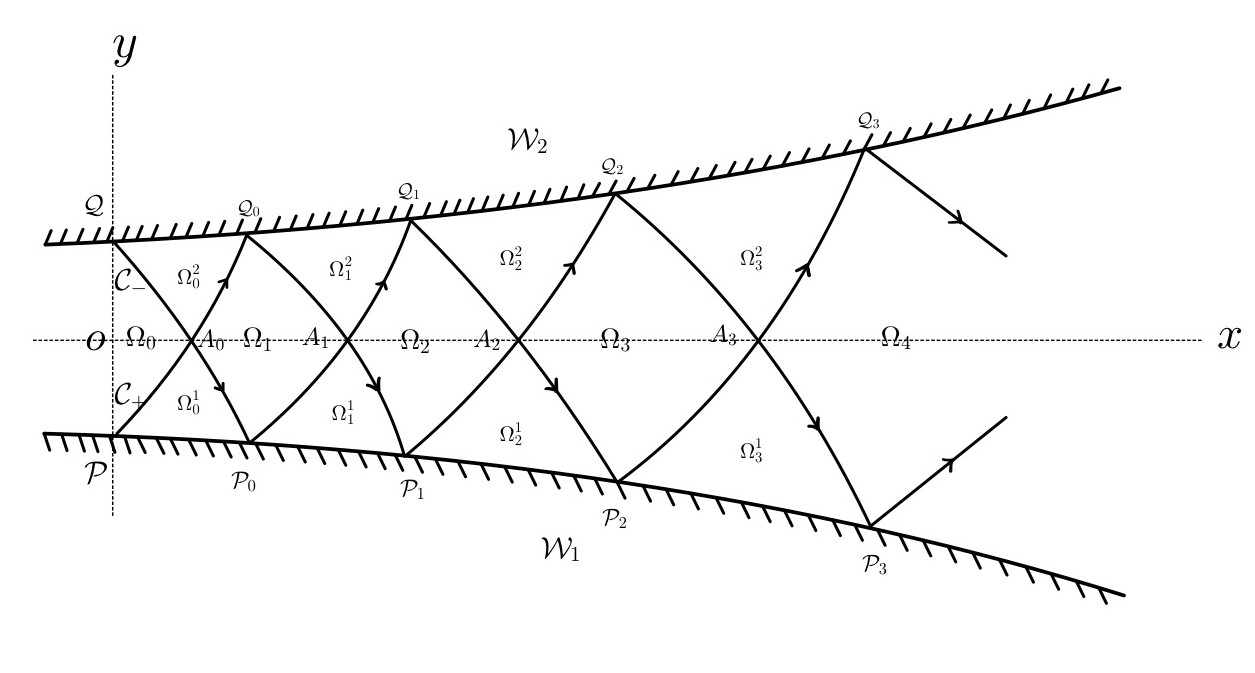}
    \caption{Global configuration of the piecewise smooth supersonic flow in a semi-infinite divergent duct.}
    \label{figure1}
\end{figure}

We consider the steady supersonic flow of a compressible gas \eqref{Euler1} through a 2-D semi-infinite divergent duct \(\Omega\). The duct is symmetric about the \(x\)-axis and its lower and upper boundaries, denoted by \(\mathcal W_1\) and \(\mathcal W_2\), respectively, are described by
\begin{equation}\label{Sec 1.2_1}
    \begin{aligned}
    \mathcal W_1&=\{(x,y)\mid y=-f(x),\ x\in[0,\infty)\},\\
    \mathcal W_2&=\{(x,y)\mid y=f(x),\ x\in[0,\infty)\}.
    \end{aligned}
\end{equation}
Here, the function $f\in C^2([0,\infty))$ is assumed to satisfy  
\begin{equation}\label{Sec 1.2_2}
    f(0)>0,\quad f'(0)=0,\quad
    f''(x)>0\quad\text{for }x\geq0,
    \quad \sup_{x\geq0}f''(x)<\infty, \quad
    f'_\infty:=\lim_{x\to+\infty}f'(x)
    \;\text{exists}.
\end{equation}
Consequently, the duct is given by
\begin{equation}\label{Sec 1.2_3}
    \Omega=\{(x,y)\mid -f(x)<y<f(x),\ x\in(0,\infty)\}.
\end{equation}
The geometry of \(\Omega\) is depicted in Figure~\ref{figure1}.

Our objective is to construct a global supersonic flow in \(\Omega\), starting from prescribed supersonic data at the entrance and subject to the impermeability of the duct walls. More precisely, we study the system \eqref{Euler1} with the boundary data
\begin{equation}\label{Sec 1.2_4}
    \begin{cases}
    (u,v,\tau,s)(0,y)
    =(u_{\mathrm{in}},v_{\mathrm{in}},\tau_{\mathrm{in}},s_{\mathrm{in}})(y),
    &-f(0)\leq y\leq f(0),\\[1mm]
    (u,v)\cdot\mathbf n_w=0,
    &\text{on }\mathcal W_1\cup\mathcal W_2,
    \end{cases}
\end{equation}
where \(\mathbf n_w\) denotes the unit normal vector to the duct walls. The incoming data are required to satisfy the following conditions:
\begin{enumerate}
    \item
    \((u_{\mathrm{in}},v_{\mathrm{in}},\tau_{\mathrm{in}},s_{\mathrm{in}})
    \in C^1[-f(0),f(0)]\);
    \label{condition1}

    \item
    \(v_{\mathrm{in}}(f(0))=v_{\mathrm{in}}(-f(0))=0\);
    \label{condition2}

    \item
    \(u_{\mathrm{in}}(y)=u_{\mathrm{in}}(-y)\),
    \(\tau_{\mathrm{in}}(y)=\tau_{\mathrm{in}}(-y)\),
    \(s_{\mathrm{in}}(y)=s_{\mathrm{in}}(-y)\) and
    \(v_{\mathrm{in}}(y)=-v_{\mathrm{in}}(-y)\)
    for \(y\in[-f(0),f(0)]\).  \label{condition3}
\end{enumerate}
The last condition imposes symmetry of the incoming flow with respect to the \(x\)-axis, consistent with the symmetry of the duct.

\begin{figure}
    \centering
    \includegraphics[width=0.6\linewidth]{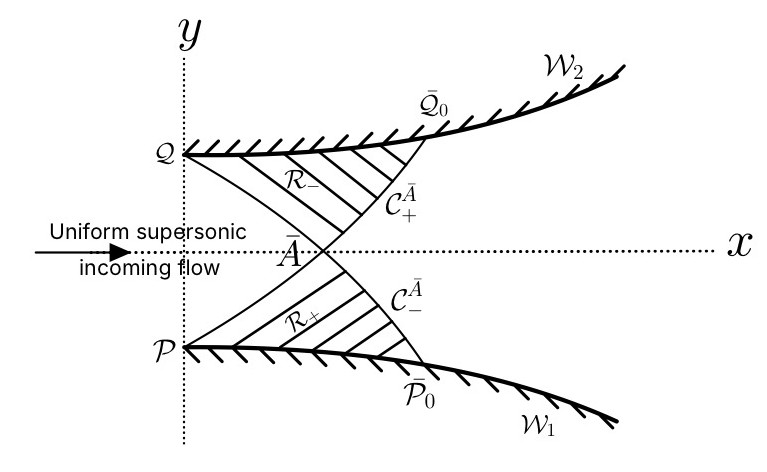}
    \caption{Simple wave regions emerging from a uniform flow state.}
    \label{figure2}
\end{figure}

To describe the characteristic configuration associated with the flow, we first consider the uniform incoming state \((u_0,0,\tau_0,s_0)\), where $\tau_0>0$ and $u_0>c_0:=\sqrt{-\tau_0^2p_\tau(\tau_0,s_0)}$. In this case, the classical theory of characteristics (see Courant and Friedrichs~\cite{Courant1948}, Chapter~IV.B) yields two simple waves, denoted by \(\mathcal R_+\) and \(\mathcal R_-\). The corresponding characteristic curves of the simple wave families are straight lines: the \(\mathcal C_+\)-characteristics emanate from the lower wall \(\mathcal W_1\), whereas the \(\mathcal C_-\)-characteristics emanate from the upper wall \(\mathcal W_2\). The two waves first interact at the point
\[
    \bar A=
    \left(
    \frac{f(0)\sqrt{u_0^2-c_0^2}}{c_0},\,0
    \right),
\]
where \(c_0\) denotes the sound speed corresponding to the uniform state. Let \(\mathcal C_-^{\bar A}\) and \(\mathcal C_+^{\bar A}\) denote the forward \(\mathcal C_-\)- and \(\mathcal C_+\)-characteristics, respectively, issuing from \(\bar A\). Their subsequent behavior gives rise to two possible configurations:

\begin{itemize}
    \item[\(\bullet\)] \textbf{Case 1.} The characteristic \(\mathcal C_-^{\bar A}\) reaches the lower wall \(\mathcal W_1\), while \(\mathcal C_+^{\bar A}\) reaches the upper wall \(\mathcal W_2\), at points denoted by \(\bar{\mathcal P}_0\) and \(\bar{\mathcal Q}_0\), respectively (see Figure~\ref{figure2}).

    \item[\(\bullet\)] \textbf{Case 2.} Neither of these two forward characteristics intersects its corresponding wall.
\end{itemize}
We establish a global existence result for Case~1 when the incoming state is a sufficiently small \(C^1\)-perturbation of the uniform state \((u_0,0,\tau_0,s_0)\). In particular, the result gives a global continuous, piecewise smooth supersonic solution of the problem \eqref{Euler1}, \eqref{Sec 1.2_4}. The precise statement is given below.

\begin{theorem}\label{mainresult}
Assume that the incoming data satisfy conditions
\ref{condition1}--\ref{condition3} and that the duct geometry satisfies
\eqref{Sec 1.2_1}--\eqref{Sec 1.2_2}. Define
\[
    \varepsilon=
    \max\left\{
    \begin{aligned}
    &\|u_{\mathrm{in}}-u_0\|_{C^1[-f(0),f(0)]},
    \quad
    \|v_{\mathrm{in}}\|_{C^1[-f(0),f(0)]},\\
    &\|\tau_{\mathrm{in}}-\tau_0\|_{C^1[-f(0),f(0)]},
    \quad
    \|s_{\mathrm{in}}-s_0\|_{C^1[-f(0),f(0)]}
    \end{aligned}
    \right\}.
\]
For Case~1, there exists a sufficiently small constant $\varepsilon_0>0$ such that,
whenever $0\leq\varepsilon<\varepsilon_0$, the boundary value problem
\eqref{Euler1}, \eqref{Sec 1.2_4} admits a global continuous, piecewise smooth supersonic solution in \(\Omega\). Furthermore, if
\[
    \arctan f'_\infty>
    \frac{\kappa_M c_{\mathrm{in}}(f(0))}
    {u_{\mathrm{in}}(f(0))},
\]
then vacuum regions form adjacent to both duct walls. The boundaries separating these regions from the gas are straight lines, each tangent to the corresponding wall at its point of formation.
\end{theorem}
\begin{remark}
Case 1 can be realized under suitable monotonicity assumptions on the sound speed. More precisely, we require the sound speed to decrease strictly along the relevant \(\mathcal C_-\) and \(\mathcal C_+\) characteristic segments connecting the first interaction point to the lower and upper duct walls, respectively, with its corresponding directional rates of decrease bounded away from zero. These monotonicity properties play an essential role in constructing a global continuous and piecewise smooth supersonic solution when the incoming flow data constitute a sufficiently small \(C^1\)-perturbation of the uniform supersonic state.
\end{remark}
The construction of the global solution proceeds through a sequence of local boundary value problems \cite{genglai2020}. We begin by solving a Cauchy problem near the duct entrance, using the prescribed incoming data. The resulting flow is then extended towards the duct walls by solving slip-boundary problems. Once these regions have been constructed, the characteristic curves generated by their boundary data determine new domains in which Goursat problems can be posed. This procedure is continued by alternating between Goursat and slip-boundary problems, with the characteristic configuration determining the geometry of each successive region. We will establish that this process terminates after finitely many extensions and thereby covers the entire duct.

A central difficulty in establishing global existence is the derivation of uniform a priori estimates, particularly in regions where the flow approaches vacuum. For isentropic and irrotational flows, the governing system can be reduced to a \(2\times2\) system through the introduction of Riemann invariants. This reduction makes it possible to establish global classical solutions to Goursat and slip-boundary problems under suitable monotonicity conditions on the boundary data; see, for instance, \cite{MR1291392, chen2014}. The situation is considerably more involved for nonisentropic rotational flows, since the resulting \(4\times4\) system does not admit such a diagonal reduction. Consequently, the techniques based on Riemann invariants are no longer directly applicable. Moreover, the general equation of state introduces additional thermodynamic dependencies into the characteristic relations. To address these difficulties, we derive characteristic equations governing the evolution of entropy and vorticity, together with suitable decompositions involving modified characteristic derivatives of the sound speed. These relations provide the essential estimates for controlling the first-order derivatives uniformly, including in the limiting regime near vacuum. We further exploit the evolution of the characteristic angles to establish the geometric properties required for the finite continuation of the solution throughout the duct.
 
The rest of the article is arranged as follows. In Section \ref{sec1}, we obtain a characteristic decomposition of two-dimensional steady non-isentropic rotational flow that is useful in order to develop a priori estimates, while the global supersonic flow solution is discussed in Section \ref{sec2}. Section \ref{sec3} provides the concluding remarks and some future directions.  


\section{Basic aspects of steady non-isentropic rotational Euler system}\label{sec1}
For a smooth solution, the system \eqref{Euler1} can be expressed in the following equivalent form:
\begin{equation}\label{Sec 2_1}
    \begin{cases}
        \displaystyle
        \left(\frac{u}{\tau}\right)_x+\left(\frac{v}{\tau}\right)_y=0,\\[2mm]
        \displaystyle
         uu_x+vu_y+\tau (p(\tau,s))_x=0, \\
         \displaystyle
         uv_x+vv_y+\tau (p(\tau,s))_y=0,\\
         \displaystyle
         us_x+vs_y=0.
    \end{cases}
\end{equation}
The system \eqref{Sec 2_1} admits the following eigenvalues: 
\begin{equation}\label{Sec 2_2}
    \Lambda_\pm=\frac{uv\pm c\sqrt{q^2-c^2}}{u^2-c^2},\; \Lambda_0=\frac{v}{u}\;\text{(double)},
\end{equation}
where $c=\sqrt{-\tau^2p_\tau(\tau,s)}$ denotes the local sound speed and $q=\sqrt{u^2+v^2}$ represents the magnitude of the flow velocity.
The system \eqref{Euler1} is hyperbolic in the supersonic region, characterized by $q>c$. In this region, two families of characteristic curves, denoted by $\mathcal{C}_+$ and $\mathcal{C}_-$, are determined by the corresponding characteristic equations, while the third family consists of streamlines $\mathcal{C}_0$.

Following \cite{chdecomposition}, we introduce the flow angle $\theta$, the Mach angle $\omega\in(0,\pi/2)$ and the characteristic inclination angles, $\alpha$ and $\beta$ through the relations
\begin{equation}\label{Sec 2_3}
    \begin{split}
        \begin{cases}
           \displaystyle
            2\theta =\alpha+\beta,\quad 2\omega=\alpha-\beta,\\
            \displaystyle
        u=\frac{c\cos\theta}{\sin\omega},\quad v=\frac{c\sin\theta}{\sin\omega}.
        \end{cases}
    \end{split}
\end{equation}
A direct computation yields
\begin{equation}\label{Sec 2_4}
    q^2\cos\alpha\cos\beta=u^2-c^2, \quad q^2\sin\alpha\sin\beta=v^2-c^2.
\end{equation}
For convenience, we introduce the following notations:
\begin{equation*}
    \begin{cases}
        \displaystyle
        \sin\omega=\bar\omega,\quad
        \kappa:=\kappa(\tau,s)=-\frac{2p_\tau(\tau,s)}{2p_\tau(\tau,s)+\tau p_{\tau\tau}(\tau,s)},\\[2mm]
       \displaystyle
    \mathbb{Q}=\frac{\kappa(\tau,s)-1}{\kappa(\tau,s)+1}-\tan^2\omega,\quad
    \mathcal{J}=-\frac{2\tau p_s(\tau,s)+\tau^2\kappa p_{\tau s}}{2c}, \\[2mm]
    \displaystyle
    \mathcal{A}=\frac{\tau\sqrt{-p_\tau}\kappa_s}{\kappa}+\frac{\tau^2\sqrt{-p_\tau}\kappa_\tau p_{\tau s}}{2p_\tau}.
    \end{cases}
\end{equation*}
Define the directional derivatives $\bar{\partial}^\pm$ and $\bar{\partial}^0$ as
\begin{equation}\label{Sec 2_5}
    \bar{\partial}^+ = \cos\alpha \partial_x+\sin\alpha \partial_y, \quad \bar{\partial}^- = \cos\beta \partial_x+\sin\beta \partial_y, \quad\bar{\partial}^0 = \cos\theta \partial_x+\sin\theta \partial_y.
\end{equation}
Further from \eqref{Sec 2_5} we obtain
\begin{equation}\label{Sec 2_6}
    \begin{cases}
        \displaystyle
        \partial_x = \frac{\sin\alpha \bar{\partial}^- -\sin\beta \bar{\partial}^+}{2\bar\omega\cos\omega},\\[2mm]
        \displaystyle
        \partial_y = \frac{\cos\beta \bar{\partial}^+ -\cos\alpha \bar{\partial}^-}{2\bar\omega\cos\omega},\\[2mm]
        \displaystyle
        \bar\partial^0 = \frac{\bar\partial^++\bar\partial^-}{2\cos\omega}.
    \end{cases}
\end{equation} 
Denote
\begin{equation}\label{Sec 2_7}
    \mathcal{B}=\frac{q^2}{2}+\int_{\tau_0}^\tau \xi\cdot p_\tau(\xi,s)d\xi.
\end{equation}
Combining \eqref{Sec 2_7}  with the momentum and entropy equations in \eqref{Sec 2_1}, we arrive at
\begin{equation}\label{Sec 2_8}
    u\mathcal{B}_x+v\mathcal{B}_y=0, \quad \bar\partial^0\mathcal{B}=0.
\end{equation}
Also from \eqref{Sec 2_1} we have
\begin{equation*}
    \begin{split}
        \tau_x&=\frac{\tau}{c^2}\left(uu_x+vv_x+s_x\int_{\tau_0}^\tau \xi p_{\tau s}(\xi,s)d\xi-\mathcal{B} _x\right), \\
        \tau_y&=\frac{\tau}{c^2}\left(uu_y+vv_y+s_y\int_{\tau_0}^\tau \xi p_{\tau s}(\xi,s)d\xi-\mathcal{B}_y\right).
    \end{split}
\end{equation*} 
Inserting these into the mass conservation equation and subsequently incorporating the relation \eqref{Sec 2_7} and the entropy equation from \eqref{Sec 2_1}, we obtain
\begin{equation}\label{Sec 2_9}
    u_x(u^2-c^2)+uvu_y+ uvv_x+v_y(v^2-c^2)=0.
\end{equation}
Define the vorticity $\zeta=u_y-v_x$. Multiplying the following system:
\begin{equation*}
    \begin{bmatrix}
        c^2-u^2 & -uv\\
        0 & -1 
    \end{bmatrix}\begin{bmatrix}
        u\\v
    \end{bmatrix}_x+\begin{bmatrix}
        -uv & c^2-v^2\\
        1 & 0 
    \end{bmatrix}\begin{bmatrix}
        u\\v
    \end{bmatrix}_y=\begin{bmatrix}
        0\\\zeta
    \end{bmatrix}
\end{equation*}
on the left by $(1,\mp c\sqrt{q^2-c^2})$, we obtain 
\begin{equation}\label{Sec 2_10}
    \begin{split}
        \bar \partial^+u+\Lambda_-\bar \partial^+v&=\frac{\zeta \bar\omega\cos \omega}{\cos\beta},\\
        \bar \partial^-u+\Lambda_+\bar \partial^-v&=-\frac{\zeta\bar\omega\cos \omega}{\cos\alpha}.
    \end{split}
\end{equation}


\subsection{Characteristic decomposition of the flow variables}

By exploiting \eqref{Sec 2_3} we have
\begin{equation}\label{Sec 2.1_1}
    \begin{split}
        \displaystyle
        \bar\partial^\pm u&= \frac{\cos\theta}{\bar\omega}\bar\partial^\pm c+\frac{c\cos\alpha\bar\partial^\pm \beta-c\cos\beta\bar\partial^\pm\alpha}{2\bar\omega^2},\\[2mm]
        \displaystyle
        \bar\partial^\pm v&= \frac{\sin\theta}{\bar\omega}\bar\partial^\pm c+\frac{c\sin\alpha\bar\partial^\pm \beta-c\sin\beta\bar\partial^\pm\alpha}{2\bar\omega^2}.
    \end{split}
\end{equation}
Substitution of the expressions in \eqref{Sec 2.1_1} into \eqref{Sec 2_10} yields
\begin{equation}\label{Sec 2.1_2}
    \begin{split}
        \displaystyle
        \bar\partial^+ c&=\frac{c(\bar\partial^+\alpha-\cos 2\omega\bar\partial^+\beta)}{2\bar\omega\cos\omega}+\zeta\bar\omega^2, \\[2mm]
        \displaystyle
        \bar\partial^-c&=\frac{c(\cos 2\omega\bar\partial^-\alpha-\bar\partial^-\beta)}{2\bar\omega\cos\omega}-\zeta\bar\omega^2.
    \end{split}
\end{equation}
The Bernoulli relation defined in \eqref{Sec 2_7}, together with the governing equations \eqref{Sec 2_1}, further gives 
\begin{equation}\label{Sec 2.1_3}
    \begin{split}       
        u\bar\partial^+u+v\bar\partial^+v+\tau p_\tau(\tau,s)\bar\partial^+\tau &=-v\zeta\cos\alpha+u\zeta\sin\alpha-\tau p_s(\tau,s)\bar\partial^+s,\\
        u\bar\partial^-u+v\bar\partial^-v+\tau p_\tau(\tau,s)\bar\partial^-\tau &=-v\zeta\cos\beta+u\zeta\sin\beta-\tau p_s(\tau,s)\bar\partial^-s.
    \end{split}
\end{equation}
Differentiating the sound speed relation $c^2=-\tau^2p_\tau(\tau,s)$ along the characteristic directions, we obtain
\begin{equation}\label{Sec 2.1_4}
    \displaystyle
        \tau p_\tau(\tau,s)\bar\partial^\pm\tau=c\kappa\bar\partial^\pm c+\frac{\tau^2\kappa p_{\tau s}\bar\partial^\pm s}{2}.
\end{equation}
Substitution of \eqref{Sec 2.1_1} and \eqref{Sec 2.1_4} into \eqref{Sec 2.1_3} leads to
\begin{equation}\label{Sec 2.1_5}
    \begin{split}
        \left(\frac{1}{\bar \omega^2}+\kappa \right)\bar\partial^+c&=\zeta+\mathcal{J}\bar\partial^+s+\frac{c\cos\omega(\bar\partial^+\alpha-\bar\partial^+\beta)}{2\bar\omega^3}, \\
        \left(\frac{1}{\bar \omega^2}+\kappa \right)\bar\partial^-c&= -\zeta+\mathcal{J}\bar\partial^-s+\frac{c\cos\omega(\bar\partial^-\alpha-\bar\partial^-\beta)}{2\bar\omega^3}.
    \end{split}
\end{equation}
The relations \eqref{Sec 2.1_2} and \eqref{Sec 2.1_5} can now be combined to obtain
\begin{equation}\label{Sec 2.1_6}
    \begin{split}
        c\bar\partial^+\alpha &=\frac{\kappa-1}{\kappa+1} \cos 2\omega \bar\partial^+\beta-\frac{\zeta\kappa\bar\omega^2\sin(2\omega)}{1+\kappa}+\frac{\mathcal{J}\sin(2\omega)\bar\partial^+s}{1+\kappa},\\
          c\bar\partial^-\beta &=\frac{\kappa-1}{\kappa+1}\cos 2\omega \bar\partial^-\alpha-\frac{\zeta\kappa\bar\omega^2\sin(2\omega)}{1+\kappa}-\frac{\mathcal{\mathcal{J}}\sin(2\omega)\bar\partial^-s}{1+\kappa}.
    \end{split}
\end{equation}
Exploring \eqref{Sec 2.1_2} and \eqref{Sec 2.1_6} gives
\begin{equation}\label{Sec 2.1_7}
    \begin{cases}
         c\bar\partial^+\beta=-(\kappa+1)\tan\omega \bar\partial^+c+\zeta\bar\omega^2\tan\omega+\mathcal{J}\tan\omega\bar\partial^+s,\\
          c\bar\partial^+\alpha=-\left(\frac{1+\kappa}{2}\right)\mathbb{Q}\sin(2\omega)\bar\partial^+c-\zeta\bar\omega^2\tan\omega+\mathcal{J}\tan\omega\cos(2\omega)\bar\partial^+s,\\
          c\bar\partial^-\alpha=(\kappa+1)\tan\omega \bar\partial^-c+\zeta\bar\omega^2\tan\omega-\mathcal{J}\tan\omega\bar\partial^-s,\\
          c\bar\partial^-\beta=\left(\frac{1+\kappa}{2}\right)\mathbb{Q}\sin(2\omega)\bar\partial^-c-\zeta\bar\omega^2\tan\omega-\mathcal{J}\tan\omega\cos(2\omega)\bar\partial^-s.
    \end{cases}
\end{equation}
Next, employ \eqref{Sec 2.1_6} and \eqref{Sec 2.1_1} to obtain
\begin{equation}\label{Sec 2.1_8}
    \begin{cases}
        \displaystyle
        \bar\partial^+u=\kappa\sin\beta\bar\partial^+c+\zeta\cos\theta\bar\omega-\mathcal{J}\sin\beta\bar\partial^+s,\\[2mm]
        \displaystyle
        \bar\partial^-u=-\kappa\sin\alpha\bar\partial^-c-\zeta\cos\theta\bar\omega+\mathcal{J}\sin\alpha\bar\partial^-s,\\[2mm]
        \displaystyle
        \bar\partial^+v=-\kappa\cos\beta\bar\partial^+c+\zeta\sin\theta\bar\omega+\mathcal{J}\cos\beta\bar\partial^+s,\\[2mm]
        \displaystyle
        \bar\partial^-v=\kappa\cos\alpha\bar\partial^-c-\zeta\sin\theta\bar\omega-\mathcal{J}\cos\alpha\bar\partial^-s.
    \end{cases}
\end{equation}
Further, exploiting $\bar\partial^0s=0$ yields
\begin{equation}\label{Sec 2.1_9}
    \begin{split}
        c(\bar\partial^-\mathcal{J}+\bar\partial^+\mathcal{J})=&-\tau \kappa\mathcal{J}_\tau(\bar\partial^-c+\bar\partial^+c),\\
        \bar\partial^+s+\bar\partial^-s=&0.
    \end{split}
\end{equation}


\subsection{Second order characteristic decompositions}

\begin{lemma}
    The commutator identities involving $\bar\partial^+$, $\bar\partial^-$ and $\bar\partial^0$ are given by \cite{simplewave2006}:
    \begin{equation}\label{Sec 2.2_1}
        \begin{split}
            &\bar\partial^0\bar\partial^+-\bar\partial^+\bar\partial^0=\frac{1}{\bar\omega}\left[\left(\cos\omega\bar\partial^0\alpha-\bar\partial^+\theta \right)\bar\partial^++ \left(\cos \omega\bar\partial^+\theta-\bar\partial^0\alpha \right)\bar\partial^0\right],\\
            &\bar\partial^-\bar\partial^+-\bar\partial^+\bar\partial^-=\frac{1}{2\bar\omega\cos\omega}\left[\left(\cos 2\omega\bar\partial^-\alpha-\bar\partial^+\beta \right)\bar\partial^++ \left(\cos 2\omega\bar\partial^+\beta-\bar\partial^-\alpha \right)\bar\partial^- \right].
        \end{split}
    \end{equation}
\end{lemma}
\begin{corollary} 
    For the entropy and vorticity, we have
    \begin{equation}\label{Sec 2.2_2}
    \begin{split}
        \bar\partial^0\left(\frac{\tau\bar\partial^+s}{c} \right)&=0,\\
        \bar\partial^0(\zeta\tau)&=\mp\frac{\tau^2\kappa p_s\bar\partial^\pm s\bar\partial^0c}{c^2}.
    \end{split}
\end{equation}
\end{corollary}
\begin{proof}
    From \eqref{Sec 2_6}, \eqref{Sec 2.1_7}, \eqref{Sec 2.1_9} and \eqref{Sec 2.2_1}, we have
\begin{equation*}
    \begin{split}
        \bar\partial^0\left(\frac{\tau\bar\partial^+s}{c} \right) &= \frac{\tau \bar\partial^0\bar\partial^+s}{c}+\frac{\bar\partial^+s\bar\partial^0\tau}{c}-\frac{\tau \bar\partial^+s\bar\partial^0c}{c^2}\\
        &=\frac{\tau}{c\bar\omega}\left[(\cos\omega\bar\partial^0\alpha-\bar\partial^+\theta) \bar\partial^+s\right]-\frac{(1+\kappa)\tau\bar\partial^+s\bar\partial^0c}{c^2}\\
        &=\frac{\tau \bar\partial^+s}{c\bar\omega}\left(\frac{\bar\partial^+\alpha+\bar\partial^-\alpha}{2}-\bar\partial^+\theta \right)-\frac{(1+\kappa)\tau\bar\partial^+s\bar\partial^0c}{c^2}\\
        &=\frac{\tau}{2c\bar\omega}(\bar\partial^-\alpha-\bar\partial^+\beta)\bar\partial^+s-\frac{(1+\kappa)\tau\bar\partial^+s\bar\partial^0c}{c^2}\\
        &=\left(\frac{1+\kappa}{c^2}\right)\tau\bar\partial^0c\bar\partial^+s-\frac{(1+\kappa)\tau\bar\partial^+s\bar\partial^0c}{c^2}\\
        &=0.
    \end{split}
\end{equation*}
The momentum relations in \eqref{Sec 2_1}, along with the definition $\zeta=u_y-v_x$, yield
\begin{equation}\label{Sec 2.2_3}
   q\bar\partial^0\zeta=u\zeta_x+v\zeta_y= -(u_x+v_y)\zeta-p_s(\tau_ys_x-\tau_xs_y).
\end{equation}
With the aid of \eqref{Sec 2_3}, \eqref{Sec 2_6}, \eqref{Sec 2.1_8} and \eqref{Sec 2.1_9}, we arrive at
\begin{equation}\label{Sec 2.2_4}
    \begin{split}
        u_x+v_y &= \frac{1}{2\bar\omega\cos\omega}\left(\sin\alpha\bar\partial^-u-\sin\beta\bar\partial^+u-\cos\alpha\bar\partial^-v+\cos\beta\bar\partial^+v \right)\\
                &= -\frac{\kappa(\bar\partial^+c+\bar\partial^-c)}{2\bar\omega\cos\omega}=-\frac{\kappa\bar\partial^0c}{\bar\omega},
    \end{split}
\end{equation}
and
\begin{equation}\label{Sec 2.2_5}
    \begin{split}
        \tau_ys_x-\tau_xs_y&= \frac{\bar\partial^+s}{2\bar\omega\cos\omega}\left((\cos\alpha+\cos\beta)\frac{\sin\beta\bar\partial^+\tau-\sin\alpha\bar\partial^-\tau}{2\bar\omega\cos\omega}-(\sin\alpha+\sin\beta)\frac{\cos\beta\bar\partial^+\tau-\cos\alpha\bar\partial^-\tau}{2\bar\omega\cos\omega} \right)\\
        &=-\frac{(\bar\partial^+\tau+\bar\partial^-\tau)\bar\partial^+s}{2\bar\omega\cos\omega}=-\frac{\bar\partial^+s\bar\partial^0\tau}{\bar\omega}=\frac{\tau\kappa\bar\partial^+s\bar\partial^0c}{c\bar\omega}.
    \end{split}
\end{equation}
Inserting \eqref{Sec 2.2_4} and \eqref{Sec 2.2_5} in \eqref{Sec 2.2_3} we obtain
\begin{equation}\label{Sec 2.2_6}
    \begin{split}
        \bar\partial^0\zeta&=\frac{\kappa\zeta\bar\partial^0c}{c}-\frac{p_s\tau\kappa\bar\partial^+s\bar\partial^0c}{c^2}.
    \end{split}
\end{equation}
Therefore, exploring \eqref{Sec 2.2_6} we obtain
\begin{equation*}
    \begin{split}
        \bar\partial^0(\zeta\tau)&=\zeta\bar\partial^0\tau+\tau \bar\partial^0\zeta\\
        &=-\frac{\tau\kappa\zeta \bar\partial^0c}{c}+ \frac{\kappa\tau\zeta\bar\partial^0c}{c}-\frac{\tau^2\kappa p_s\bar\partial^+s\bar\partial^0c}{c^2}\\
        &=-\frac{\tau^2\kappa p_s\bar\partial^+s\bar\partial^0c}{c^2}.
    \end{split}
\end{equation*}
\end{proof}
For subsequent estimates, we introduce the notations
\begin{equation}\label{Sec 2.2_7}
    X:= \bar\partial^+ c-\frac{\mathcal{J}\bar\partial^+ s}{\kappa},\quad Y:= \bar\partial^- c-\frac{\mathcal{J}\bar\partial^- s}{\kappa}.
\end{equation}
\begin{corollary}\label{corollary1} The characteristic relations satisfied by $X$ and $Y$ are expressed as follows:
\begin{equation}\label{Sec 2.2_8}
\begin{aligned}
c\bar{\partial}^{-}X
={}&\frac{(1+\kappa)X^2}{2\cos^2\omega}
+\frac{XY}{2\cos^2\omega}
\left(1+\kappa-\kappa\sin^2 2\omega\right)
+\tau\kappa_\tau XY+(A_{11}X+A_{12}Y)\zeta\bar{\omega}^2\\
&+(A_{13}X+A_{14}Y)\mathcal{J}\bar{\partial}^{+}s
+A_{15}(\mathcal{J}\bar{\partial}^{+}s)^2
+A_{16}\mathcal{J}\bar{\partial}^{+}s\zeta\bar{\omega}^2\\
&+(\widetilde{A}_{11}X+\widetilde{A}_{12}Y)
\mathcal{A}\bar{\partial}^{+}s
+\widetilde{A}_{13}\mathcal{A}\mathcal{J}
(\bar{\partial}^{+}s)^2+(\widetilde{A}_{14}X+\widetilde{A}_{15}Y)
\mathcal{F}\bar{\partial}^{+}s,\\[2mm]
c\bar{\partial}^{+}Y
={}&\frac{(1+\kappa)Y^2}{2\cos^2\omega}
+\frac{XY}{2\cos^2\omega}
\left(1+\kappa-\kappa\sin^2 2\omega\right)
+\tau\kappa_\tau XY+(A_{21}X+A_{22}Y)\zeta\bar{\omega}^2\\
&+(A_{23}X+A_{24}Y)\mathcal{J}\bar{\partial}^{+}s
+A_{25}(\mathcal{J}\bar{\partial}^{+}s)^2+A_{26}\mathcal{J}\bar{\partial}^{+}s\zeta\bar{\omega}^2\\
&+(\widetilde{A}_{21}X+\widetilde{A}_{22}Y)
\mathcal{A}\bar{\partial}^{+}s
+\widetilde{A}_{23}\mathcal{A}\mathcal{J}
(\bar{\partial}^{+}s)^2+(\widetilde{A}_{24}X+\widetilde{A}_{25}Y)
\mathcal{F}\bar{\partial}^{+}s,
\end{aligned}
 \end{equation}
where $\mathcal{F}=-\frac{\tau p_s}{2c}$, $A_{ij}=\frac{h_{ij}(\bar{\omega};\kappa)}{\cos^2\omega}$ and $\widetilde{A}_{ik}=\frac{\widetilde{h}_{ik}(\bar{\omega};\kappa)}
{\cos^2\omega}$, with $h_{ij}$ and $\widetilde{h}_{ik}$ being polynomial functions of $\bar{\omega}$ with state-dependent coefficients, for $i=1,2$, $j=1,2,\ldots,6$ and
$k=1,2,\ldots,5$.
\end{corollary}
\begin{proof}
We begin by deriving the second-order characteristic decomposition of $u$ from \eqref{Sec 2.1_8}
\begin{equation}\label{Sec 2.2_9}
    \begin{split}
        \bar\partial^-\bar\partial^+u-\bar\partial^+\bar\partial^-u= &\bar\partial^-(\kappa\sin\beta\bar\partial^+c+\zeta\cos\theta\bar\omega-\sin\beta\mathcal{J}\bar\partial^+s)-\bar\partial^+(-\kappa\sin\alpha\bar\partial^-c-\zeta\cos\theta\bar\omega+\sin\alpha\mathcal{J}\bar\partial^-s)\\
        =&\kappa\sin\alpha\bar\partial^+\bar\partial^-c
        +\kappa\sin\beta\bar\partial^-\bar\partial^+c
        + (\sin\beta  \bar\partial^-\kappa +\kappa\cos\beta  \bar\partial^-\beta)\bar\partial^+c\\
        &+ \bar\partial^-c(\sin\alpha\bar\partial^+\kappa +\kappa\cos\alpha \bar\partial^+\alpha)
        + \bar\partial^-(\zeta\cos\theta\bar\omega)
        + \bar\partial^+(\zeta\cos\theta\bar\omega)\\
        &- \bar\partial^-(\mathcal{J}\sin\beta\bar\partial^+s)
        - \bar\partial^+(\mathcal{J}\sin\alpha\bar\partial^-s).
    \end{split}
\end{equation}
Using \eqref{Sec 2.2_1} for $c$ in \eqref{Sec 2.2_9}, we obtain
\begin{equation}\label{Sec 2.2_10}
    \begin{split}
        \bar\partial^-\bar\partial^+u-\bar\partial^+\bar\partial^-u= 
        & \kappa(\sin\alpha+\sin\beta)\bar\partial^-\bar\partial^+c
        -\frac{\kappa\sin\alpha}{\sin 2\omega}
        \left[
        \left(\cos 2\omega\bar\partial^-\alpha-\bar\partial^+\beta \right)\bar\partial^+c
        + \left(\cos 2\omega\bar\partial^+\beta-\bar\partial^-\alpha \right)\bar\partial^-c 
        \right]\\       
        & + \bar\partial^+c(\sin\beta  \bar\partial^-\kappa +\kappa\cos\beta  \bar\partial^-\beta)
        + \bar\partial^-c(\sin\alpha\bar\partial^+\kappa +\kappa\cos\alpha \bar\partial^+\alpha)\\
        &+ \bar\partial^-(\zeta\cos\theta\bar\omega)
        + \bar\partial^+(\zeta\cos\theta\bar\omega)
        - \bar\partial^-(\mathcal{J}\sin\beta\bar\partial^+s)
        - \bar\partial^+(\mathcal{J}\sin\alpha\bar\partial^-s).
    \end{split}
\end{equation}
Similarly, applying \eqref{Sec 2.2_1} to $u$ and incorporating \eqref{Sec 2.1_8} and \eqref{Sec 2.2_10}, we have
\begin{equation}\label{Sec 2.2_11}
    \begin{split}
        c(\sin\beta +\sin\alpha)\bar\partial^-\bar\partial^+c 
            = &-\frac{c}{\sin 2\omega}
              \bigg[
                  (\sin\alpha +\sin\beta)(\bar\partial^+\beta-\cos 2\omega\bar\partial^-\alpha)
                  +\cos\beta\sin 2\omega\bar\partial^-\beta
              \bigg] \bar\partial^+c\\
              & - c\cos\alpha\bar\partial^+\alpha\bar\partial^-c 
              - \frac{c\zeta\cos\theta\bar\omega}{\kappa\sin 2\omega}
              \bigg[
                     (\cos 2\omega+1)(\bar\partial^+\beta-\bar\partial^-\alpha)
              \bigg]\\
              & -\frac{c}{\kappa}
              \left(
                \sin\alpha\bar\partial^+\kappa\bar\partial^-c
                +\sin\beta\bar\partial^-\kappa\bar\partial^+c 
              \right)
              - \frac{c}{\kappa}
            \bigg(
               \bar\partial^-(\zeta\bar\omega\cos\theta)
               +\bar\partial^+(\zeta\bar\omega\cos\theta)
            \bigg)\\
              & + \frac{c}{\kappa}
            \bigg(\bar\partial^-(\mathcal{J}\sin\beta\bar\partial^+s) 
                + \bar\partial^+(\mathcal{J}\sin\alpha\bar\partial^-s)
            \bigg)\\
            & - \frac{c}{\kappa\sin 2\omega}
             \bigg[
               \left(\cos 2\omega\bar\partial^-\alpha-\bar\partial^+\beta \right)
               \mathcal{J}\sin\beta\bar\partial^+s
               - \left(\cos 2\omega\bar\partial^+\beta-\bar\partial^-\alpha \right)
               \mathcal{J} \sin\alpha\bar\partial^-s
               \bigg].
    \end{split}
\end{equation}
We compute the right-hand side of \eqref{Sec 2.2_11} term by term.

We first evaluate the initial contribution with the help of \eqref{Sec 2_3} and \eqref{Sec 2.1_7}:
\begin{equation}\label{Sec 2.2_12}
    \begin{split}
     \text{Set}\;\;  f_1 =& -\frac{c\bar\partial^+c}{\sin 2\omega}
              \bigg[
                  (\sin\alpha +\sin\beta)(\bar\partial^+\beta-\cos 2\omega\bar\partial^-\alpha)
                  +\cos\beta\sin 2\omega\bar\partial^-\beta
              \bigg]  
              - c\cos\alpha\bar\partial^+\alpha\bar\partial^-c\\
              = & \left(\frac{1+\kappa}{2}\right) \mathbb{Q}\cos\alpha\sin 2\omega \bar\partial^+c\bar\partial^-c
              + \frac{(\sin\alpha+\sin\beta)}{\sin 2\omega} 
              \bigg[                
                    (1+\kappa)\tan\omega\bar\partial^+c
                    + (1+\kappa)\tan\omega\cos 2\omega\bar\partial^-c \\
             &    - \left(\frac{1+\kappa}{2}\right) \mathbb{Q}\cos\beta\sin^2 2\omega\bar\partial^-c
             \bigg] \bar\partial^+c
             + \overbrace{\zeta\bar\omega^2\cos\alpha \tan\omega\bar\partial^-c}^{\text{First group}}
             - \underbrace{\cos\alpha\tan\omega\cos 2\omega \mathcal{J}\bar\partial^+s\bar\partial^-c}_{\text{Second group}}\\
             & - \overbrace{\frac{\zeta\bar\omega^2\tan\omega \bar\partial^+c}{\sin 2\omega}}^{\text{First group}}
             \bigg[
               (\sin\alpha+\sin\beta)(1-\cos 2\omega)
                -\cos\beta\sin 2\omega
             \bigg] \\
             &- \underbrace{\frac{\mathcal{J}\tan\omega\bar\partial^+s\bar\partial^+c}{\sin 2\omega}}_{\text{Second group}}
             \bigg[
               (\sin\alpha+\sin\beta)(1-\cos 2\omega) 
                +\cos 2\omega \sin 2\omega \cos\beta
             \bigg]\\
             = & (\sin\alpha+\sin\beta)(1+\kappa)
             \Bigg[
                \frac{(\bar\partial^+c)^2}{2\cos^2 \omega}
                + \left(\frac{\cos 2\omega}{2\cos^2\omega}
                    -\mathbb{Q}\bar\omega^2
                  \right) \bar\partial^+c\bar\partial^-c
             \Bigg]
             + \zeta \bar\omega^2\cos\alpha\tan\omega(\bar\partial^-c+\bar\partial^+c)\\
             & -\cos\alpha\tan\omega\cos 2\omega\mathcal{J}\bar\partial^+s(\bar\partial^-c+\bar\partial^+c)
               - \tan\omega\sin 2\omega (\sin\alpha+\sin\beta)\mathcal{J}\bar\partial^+s\bar\partial^+c\\  
            = & (\sin\alpha+\sin\beta)
             \Bigg[
                \frac{(1+\kappa)(\bar\partial^+c)^2}{2\cos^2 \omega}
                +\frac{(\kappa+1-\kappa\sin^22\omega)\bar\partial^-c\bar\partial^+c}{2\cos^2\omega} 
             \Bigg] 
             + \zeta\bar\omega^2 \cos\theta \cos\omega \tan\omega (\bar\partial^-c+\bar\partial^+c) \\
            & - \zeta\bar\omega^3 \sin\theta \tan\omega (\bar\partial^-c+\bar\partial^+c)
              - \bar\omega\cos\theta\cos 2\omega \mathcal{J}\bar\partial^+s(\bar\partial^-c+\bar\partial^+c)\\
            & + \bar\omega\sin\theta\tan\omega\cos 2\omega \mathcal{J}\bar\partial^+s(\bar\partial^-c+\bar\partial^+c)
             - \tan\omega\sin 2\omega (\sin\alpha+\sin\beta) \mathcal{J}\bar\partial^+s \bar\partial^+c.
    \end{split}
\end{equation}
The second contribution in \eqref{Sec 2.2_11} can be expressed using \eqref{Sec 2.1_7} as
\begin{equation}\label{Sec 2.2_13}
    \begin{split}
        \text{Set}\;\;  f_2 
               = & - \frac{c\zeta\cos\theta\bar\omega}{\kappa\sin 2\omega}
              \bigg[
                 (\cos 2\omega+1)(\bar\partial^+\beta-\bar\partial^-\alpha)
              \bigg] \\
              = & - \frac{\zeta\cos\theta\cos\omega}{\kappa}
              \bigg(
                    - (\kappa+1)\tan\omega\bar\partial^+c
                    + \zeta\bar\omega^2\tan\omega
                    + \mathcal{J}\tan\omega\bar\partial^+s
                    - (\kappa+1)\tan\omega \bar\partial^-c\\
                   & \hspace{35mm}
                    - \zeta\bar\omega^2\tan\omega
                    + \mathcal{J}\tan\omega\bar\partial^-s
              \bigg)\\
              = & \frac{\zeta \bar\omega (1+\kappa)\cos\theta(\bar\partial^+c+\bar\partial^-c)}{\kappa}.
    \end{split}
\end{equation}
Next, we employ \eqref{Sec 2.1_4} to obtain 
\begin{equation}\label{Sec 2.2_14}
    \begin{split}
        \text{Set}\;\;  f_3 
               = & -\frac{c}{\kappa}
              \left(
                \sin\alpha\bar\partial^+\kappa\bar\partial^-c
                +\sin\beta\bar\partial^-\kappa\bar\partial^+c 
              \right)\\
              = & \tau\kappa_\tau\bar\partial^+c\bar\partial^-c(\sin\alpha+\sin\beta)
               - \mathcal{A} \bar\partial^+s
               \bigg[
                 \bar\omega\cos\theta(\bar\partial^+c+\bar\partial^-c)
                 +\cos\omega\sin\theta(\bar\partial^-c-\bar\partial^+c)
               \bigg].
    \end{split}
\end{equation}

The following contribution is evaluated by combining \eqref{Sec 2.1_7} with \eqref{Sec 2.2_6}:
\begin{equation}\label{Sec 2.2_144}
    \begin{split}
        \text{Set}\;\;  f_4
               = & - \frac{c}{\kappa}
            \bigg(
               \bar\partial^-(\zeta\bar\omega\cos\theta)
               +\bar\partial^+(\zeta\bar\omega\cos\theta)
            \bigg)\\
               = & - \frac{c\zeta }{\kappa}
            \bigg(
               \bar\partial^-(\bar\omega\cos\theta)
               +\bar\partial^+(\bar\omega\cos\theta)
            \bigg)
               - \frac{c\bar\omega\cos\theta}{\kappa}
            \left(
              \bar\partial^-\zeta 
              + \bar\partial^+\zeta 
            \right)\\
            = & \frac{c\bar\omega \zeta\sin\theta}{\kappa}
             (\bar\partial^-\theta+\bar\partial^+\theta)
             - \frac{c\zeta\cos\omega\cos\theta}{\kappa}
             (\bar\partial^-\omega+\bar\partial^+\omega)
             -\frac{2c\bar\omega\cos\theta\cos\omega \bar\partial^0\zeta}{\kappa} \\ 
            =& \frac{\bar\omega \zeta\sin\theta}{2\kappa}
              \Bigg[
                (1+\kappa)\tan\omega
                + \frac{(1+\kappa)\mathbb{Q}\sin 2\omega}{2}
              \Bigg]
              (\bar\partial^-c-\bar\partial^+c)
              + \frac{\zeta\bar\omega\sin\theta\tan\omega(1+\cos 2\omega)\mathcal{J}\bar\partial^+s}{\kappa} \\
              &- \frac{\cos\omega \zeta\cos\theta}{2\kappa}
              \Bigg[
                (1+\kappa)\tan\omega
                - \frac{(1+\kappa)\mathbb{Q}\sin 2\omega}{2}
              \Bigg]
              (\bar\partial^-c+\bar\partial^+c)  
              -\frac{2c\bar\omega\cos\theta\cos\omega \bar\partial^0\zeta}{\kappa} \\ 
              = & \zeta \bar\omega^2\sin\theta\cos\omega
                (\bar\partial^-c-\bar\partial^+c)
                +\frac{ 2\zeta\bar\omega\sin\theta\cos^2\omega\tan\omega\mathcal{J}\bar\partial^+s}{\kappa}\\
             & + \zeta\bigg(
                \bar\omega\cos\theta\cos^2\omega
                - \frac{(1+\kappa)\bar\omega\cos\theta}{\kappa}
             \bigg) (\bar\partial^-c+\bar\partial^+c)
             -\zeta\bar\omega\cos\theta(\bar\partial^+c+\bar\partial^-c)\\
            & + \frac{p_s\bar\omega\cos\theta\bar\partial^+s(\bar\partial^+c+\bar\partial^-c)}{\sqrt{-p_\tau}}.
    \end{split}
\end{equation}
The next contribution is computed by employing \eqref{Sec 2.1_9} and \eqref{Sec 2.2_1}:
\begin{equation}\label{Sec 2.2_15}
    \begin{split}
        \text{Set}\;\;  f_5
               = & \frac{c}{\kappa}
                 \bigg(\bar\partial^-(\mathcal{J}\sin\beta\bar\partial^+s) 
                   + \bar\partial^+(\mathcal{J}\sin\alpha\bar\partial^-s)
                 \bigg) \\
               = & \tau\mathcal{J}_\tau\sin\alpha(\bar\partial^+c+\bar\partial^-c)\bar\partial^+s
                   + \frac{c(\sin\alpha+\sin\beta)\bar\partial^-\mathcal{J}\bar\partial^+s}{\kappa}\\
                 & + \frac{c}{\kappa}
                 \bigg(
                   \cos\beta\mathcal{J}\bar\partial^+s\bar\partial^-\beta+\mathcal{J}\cos\alpha\bar\partial^+\alpha\bar\partial^-s           
                 \bigg)
                    + \frac{c\mathcal{J}(\sin\alpha+\sin\beta)\bar\partial^-\bar\partial^+s}{\kappa}\\
                  & + \frac{c\sin\alpha \mathcal{J}}{\kappa \sin 2\omega}
                 \bigg[
                     (\bar\partial^-\alpha-\cos 2\omega\bar\partial^+\beta)\bar\partial^-s
                   - (\cos 2\omega\bar\partial^-\alpha-\bar\partial^+\beta)\bar\partial^+s
                  \bigg]\\
                 = & \tau\mathcal{J}_\tau(\bar\omega\cos\theta+\sin\theta\cos\omega)\bar\partial^+s(\bar\partial^-c+\bar\partial^+c)
                     + \frac{c(\sin\alpha+\sin\beta)\bar\partial^-(\mathcal{J}\bar\partial^+s)}{\kappa}\\
                   & + \frac{\mathcal{J}c}{\kappa}
                 \bigg(
                   \cos\beta\bar\partial^+s\bar\partial^-\beta+\cos\alpha\bar\partial^+\alpha\bar\partial^-s           
                 \bigg)
                   \\
                  & - \frac{c\mathcal{J}\sin\alpha}{\kappa \sin 2\omega}
                 \bigg[
                    (\cos 2\omega\bar\partial^+\beta-\bar\partial^-\alpha)\bar\partial^-s
                   + (\cos 2\omega\bar\partial^-\alpha-\bar\partial^+\beta)\bar\partial^+s
                 \bigg]. 
    \end{split}
\end{equation}
The next term can be written with the help of \eqref{Sec 2.1_7} as
\begin{equation}\label{Sec 2.2_16}
    \begin{split}
        \text{Set}\;\;  f_6
               = & \frac{c\mathcal{J}}{\kappa\sin 2\omega}
               \left( 
                   \bar\partial^+\beta-\cos2  \omega \bar\partial^-\alpha
               \right)\bar\partial^+s\\
               = & \frac{\mathcal{J}\bar\partial^+s}{2\kappa\cos^2\omega}
               \bigg[
                  - (1+\kappa)(\cos2\omega\bar\partial^-c+\bar\partial^+c)
                  + (1-\cos2\omega)\zeta\bar\omega^2
                  - (\cos2\omega-1)\mathcal{J}\bar\partial^+s
               \bigg].
    \end{split}
\end{equation}
Finally exploiting \eqref{Sec 2.1_7}, we obtain
\begin{equation}\label{Sec 2.2_17}
    \begin{split}
        \text{Set}\;\;  f_7
               = & \frac{c\mathcal{J}}{\kappa}
               \left(
                   \cos\beta\bar\partial^-\beta\bar\partial^+s
                  + \cos\alpha\bar\partial^+\alpha\bar\partial^-s 
               \right)\\
               = & \frac{c\mathcal{J} \bar\partial^+s}{\kappa}
               \bigg[
                  \cos\theta\cos\omega(\bar\partial^-\beta-\bar\partial^+\alpha)
                  + \bar\omega \sin\theta(\bar\partial^-\beta+\bar\partial^+\alpha)
               \bigg]\\
               = & \bigg[
                   \left(\frac{\kappa-1}{\kappa}\right)
                   \mathcal{J} \bar\omega\cos\theta\cos^2\omega\bar\partial^+s
                   - \left(\frac{\kappa+1}{\kappa}\right)
                   \mathcal{J} \bar\omega^3\cos\theta\bar\partial^+s
               \bigg]
               (\bar\partial^+c+\bar\partial^-c)\\
               & + \left(\frac{\kappa+1}{2}\right)
                  \left( \frac{\kappa-1}{\kappa+1}-\tan^2\omega\right)
                  \bar\omega\sin\theta\sin2\omega 
                  (\bar\partial^-c-\bar\partial^+c) 
                 \frac{ \mathcal{J}\bar\partial^+s}{\kappa} \\
               & +(-2\zeta\bar\omega^2\tan\omega+2\mathcal{J}\tan\omega\cos2\omega\bar\partial^+s)
                \frac{\bar\omega \sin\theta \mathcal{J}\bar\partial^+s}{\kappa}. 
    \end{split}
\end{equation}
Exploring the values of $f_1,\ldots,f_7$ from \eqref{Sec 2.2_12}–\eqref{Sec 2.2_17}, along with \eqref{Sec 2.2_7}, into \eqref{Sec 2.2_11} and employing the identity $\sin\alpha+\sin\beta=2\sin\theta\cos \omega$, we recover the required relations after cancellation of the terms involving $\cos\theta$. Hence, the corollary follows.
\end{proof}
We introduce the following auxiliary variables for the subsequent analysis:
\begin{equation}\label{Sec 2.2_18}
    \delta_1=\zeta\tau, \quad \delta_2=\frac{\tau\bar\partial^+s}{c}.
\end{equation}
By the definitions of $\delta_1$ and $\delta_2$ in \eqref{Sec 2.2_18} we obtain
\begin{equation}\label{Sec 2.2_19}
    \zeta \bar\omega^2=\frac{c^2\delta_1}{\tau q^2}, \quad \bar\partial^+s=\frac{c\delta_2}{\tau}.
\end{equation}
By exploiting \eqref{Sec 2.2_19} into \eqref{Sec 2.2_8}, we have
\begin{equation}\label{Sec 2.2_20}
    \begin{split}
        c\bar\partial^-X&=\frac{(1+\kappa)X^2}{2\cos^2\omega} + \frac{XY}{2\cos^2\omega}\left(1+\kappa-\kappa\sin^2 2\omega \right) + \tau\kappa_\tau XY+(A_{11}X+A_{12}Y)\frac{c^2\delta_1}{\tau q^2}\\
        & \hspace{6mm}+(A_{13}X+A_{14}Y)\frac{c\delta_2\mathcal J}{\tau}+\frac{c^2\delta_2^2\mathcal J^2 A_{15}}{\tau^2}+\frac{c^3\delta_1\delta_2 \mathcal{J}A_{16}}{\tau^2q^2}+(\widetilde A_{11}X+\widetilde A_{12}Y)\frac{c\delta_2\mathcal A}{\tau}\\
        & \hspace{6mm}+\frac{c^2\delta_2^2\mathcal A\mathcal J \widetilde A_{13}}{\tau^2}+(\widetilde A_{14}X+\widetilde A_{15}Y)\frac{c\delta_2\mathcal F}{\tau},\\
        c\bar\partial^+Y&=\frac{(1+\kappa)Y^2}{2\cos^2 \omega}+\frac{XY}{2\cos^2 \omega}\left(\kappa+1-\kappa\sin^2 2\omega \right)+ \tau\kappa_\tau XY+(A_{21}X+A_{22}Y)\frac{c^2\delta_1}{\tau q^2}\\
        & \hspace{6mm} +(A_{23}X+A_{24}Y)\frac{c\delta_2\mathcal J}{\tau}+\frac{c^2\delta_2^2\mathcal J^2 A_{25}}{\tau^2}+\frac{c^3\delta_1\delta_2 \mathcal{J}A_{26}}{\tau^2q^2}+(\widetilde A_{21}X+\widetilde A_{22}Y)\frac{c\delta_2\mathcal A}{\tau}\\
        & \hspace{6mm} + \frac{c^2\delta_2^2\mathcal A\mathcal J \widetilde A_{23}}{\tau^2}+(\widetilde A_{24}X+\widetilde A_{25}Y)\frac{c\delta_2\mathcal F}{\tau}.
    \end{split}
\end{equation}
Furthermore, from \eqref{Sec 2.2_8}, we derive the following identities for any constant $\nu_0>0$:
\begin{equation}\label{Sec 2.2_21}
\begin{aligned}
c\bar\partial^-\left(\frac{X}{c^{\nu_0}}\right)
&=\frac{1}{c^{\nu_0}}\Bigg[
\frac{(1+\kappa)X^2}{2\cos^2\omega}
+\frac{XY}{2\cos^2\omega}
\left(1+\kappa-\kappa\sin^2 2\omega\right)
+(\tau\kappa_\tau-\nu_0)XY\\
&\quad+(\widehat B_{11}X+\widehat B_{12}Y)
\frac{c^2\delta_1}{\tau q^2}
+(\widehat B_{13}X+\widehat B_{14}Y)
\frac{\mathcal J c\delta_2}{\tau}
+\widehat B_{15}\frac{\mathcal J^2c^2\delta_2^2}{\tau^2}\\
&\quad+\widehat B_{16}
\frac{\mathcal J c^3\delta_1\delta_2}{\tau^2q^2}
+(\widetilde A_{11}X+\widetilde A_{12}Y)
\frac{\mathcal A c\delta_2}{\tau}
+\widetilde A_{13}
\frac{\mathcal A\mathcal J c^2\delta_2^2}{\tau^2}
+(\widetilde A_{14}X+\widetilde A_{15}Y)
\frac{\mathcal F c\delta_2}{\tau}
\Bigg],\\
c\bar\partial^+\left(\frac{Y}{c^{\nu_0}}\right)
&=\frac{1}{c^{\nu_0}}\Bigg[
\frac{(1+\kappa)Y^2}{2\cos^2\omega}
+\frac{XY}{2\cos^2\omega}
\left(1+\kappa-\kappa\sin^2 2\omega\right)
+(\tau\kappa_\tau-\nu_0)XY\\
&\quad+(\widehat B_{21}X+\widehat B_{22}Y)
\frac{c^2\delta_1}{\tau q^2}
+(\widehat B_{23}X+\widehat B_{24}Y)
\frac{\mathcal J c\delta_2}{\tau}
+\widehat B_{25}\frac{\mathcal J^2c^2\delta_2^2}{\tau^2}\\
&\quad+\widehat B_{26}
\frac{\mathcal J c^3\delta_1\delta_2}{\tau^2q^2}
+(\widetilde A_{21}X+\widetilde A_{22}Y)
\frac{\mathcal A c\delta_2}{\tau}
+\widetilde A_{23}
\frac{\mathcal A\mathcal J c^2\delta_2^2}{\tau^2}
+(\widetilde A_{24}X+\widetilde A_{25}Y)
\frac{\mathcal F c\delta_2}{\tau}
\Bigg],
\end{aligned}
\end{equation}
where $\widehat B_{13}=A_{13}+\frac{\nu_0}{\kappa}$, $\widehat B_{24}=A_{24}-\frac{\nu_0}{\kappa}$ and $\widehat B_{ij}=A_{ij}$ for the remaining values of $i$ and $j$.


\section{Global analysis of supersonic flows in a semi-infinite divergent duct}\label{sec2}


\subsection{Centered simple wave}
We first introduce a centered simple wave for the system under consideration \cite{liboundaryvalue}.

Let $\alpha_0$ denote the $\mathcal C_+$ characteristic angle corresponding to the incoming state $(u_0,0,\tau_0,s_0)$ and let $\alpha_v$ denote the limiting $\mathcal C_+$
characteristic angle as the flow approaches vacuum. A $\mathcal{C}_+$-type centered simple wave is a one-parameter family of flow states in which all $\mathcal{C}_+$ characteristics are straight lines emanating from a common point. Taking $(0,0)$ as the center, the flow variables depend only on the characteristic angle $\alpha=\arctan(y/x)$. Accordingly, we write
\[
(u,v,c)(x,y)
=(\widehat u,\widehat v,\widehat c)(\alpha).
\]
We next establish a property of this centered simple wave.
\begin{lemma}
Suppose that $(u,v,c)(x,y)
=(\widehat u,\widehat v,\widehat c)(x,\alpha)$,
where $y=x\tan\alpha$, is a $\mathcal C_+$-type
centered simple wave solution in the supersonic region,
generated by the uniform incoming state
$(u_0,0,c_0)$.
Then its principal part
$(\widehat u,\widehat v,\widehat c)(\alpha)$ satisfies \cite{Courant1948}
\begin{equation}\label{Sec 3.1_1}
    \begin{cases}
        \displaystyle
        \frac{d\widehat u}{d\alpha}
        +\tan\alpha\frac{d\widehat v}{d\alpha}=0,\\[2mm]
        \displaystyle
        \frac{\widehat q^2(\alpha)}{2}
        +\int_{\tau_0}^{\widehat\tau(\alpha)}
        \xi p_\tau(\xi,s_0)\,d\xi
        =\text{const.},\\
        \displaystyle
        \tan\alpha=
        \frac{
        \widehat u(\alpha)\widehat v(\alpha)
        +\widehat c(\alpha)
        \sqrt{\widehat u^2(\alpha)+\widehat v^2(\alpha)
        -\widehat c^2(\alpha)}
        }{
        \widehat u^2(\alpha)-\widehat c^2(\alpha)
        },
    \end{cases}
\end{equation}
where
\[
\widehat q^2=\widehat u^2+\widehat v^2,\qquad
\widehat c^2=-\widehat\tau^2p_\tau(\widehat\tau,s_0).
\]
\end{lemma}
\begin{proof}
Since the incoming flow is uniform, the entropy transport equation and the vorticity transport equation yield
\[
s(x,y)=s_0,\qquad \zeta=u_y-v_x=0
\]
throughout the centered simple wave.

Substituting the representation
$(u,v,c)(x,y)=(\widehat u,\widehat v,\widehat c)(x,\alpha)$,
where $y=x\tan\alpha$, into the irrotationality condition gives
\[
-x\sec^2\alpha\frac{\partial\widehat v}{\partial x}
+\frac{\partial\widehat u}{\partial\alpha}
+\tan\alpha\frac{\partial\widehat v}{\partial\alpha}=0.
\]
Taking the limit as $x\to0$ yields the first identity in
\eqref{Sec 3.1_1}. Moreover, the Bernoulli relation gives
\[
\frac{\widehat q^2}{2}
+\int_{\tau_0}^{\widehat\tau}\xi p_\tau(\xi,s_0)\,d\xi
=\frac{u_0^2}{2}.
\]
Finally, the last identity follows from the characteristic slope
$\Lambda_+(\widehat u,\widehat v,\widehat c)=\tan\alpha$.
Hence, the lemma follows.
\end{proof}
The $\mathcal{C}_-$-type simple wave can be constructed in an analogous manner.
\begin{theorem}\label{simplewaveth}
Assume $c_0<u_0$. Then there exists a centered simple wave \(\mathcal R_+\), which holds
\begin{equation}\label{Simple_1}
   \begin{cases}
   \displaystyle
       \widehat u(\alpha)=c(\alpha)\sin\alpha+\sqrt{u_0^2+\tau_0^2p_\tau(\tau_0,s_0)+\int_{\tau_0}^{\widehat\tau(\alpha)}\xi^2p_{\tau\tau}(\xi,s_0)\;d\xi}\cos\alpha,\\
       \displaystyle
       \widehat v(\alpha)=-c(\alpha)\cos\alpha+\sqrt{u_0^2+\tau_0^2p_\tau(\tau_0,s_0)+\int_{\tau_0}^{\widehat\tau(\alpha)}\xi^2p_{\tau\tau}(\xi,s_0)\;d\xi}\sin\alpha,\\
       \displaystyle
       \widehat c(\alpha)=c_0+\int_{\alpha_0}^\alpha \frac{1}{1+\kappa(\widehat\tau(\eta),s_0)}
\sqrt{u_0^2+\tau_0^2p_\tau(\tau_0,s_0)
+\int_{\tau_0}^{\widehat\tau(\eta)}
\xi^2p_{\tau\tau}(\xi,s_0)\,d\xi}\,d\eta,
   \end{cases}
\end{equation}
where $\alpha=\arctan(y/x)$ is $\mathcal{C}_+$ characteristic angle.
\end{theorem}
\begin{proof}
Exploring \eqref{Sec 2.1_4} and \eqref{Sec 2.1_7}, we obtain
\begin{equation*}
         \begin{split}
             \bar\partial^-\alpha &=-\frac{\sqrt{u_0^2-2\int_{\tau_0}^\tau \xi p_{\tau}(\xi,s_0)d\xi+\tau^2p_\tau(\tau,s_0)}}{2c}\bar\partial^-\tau\\
             &=-\frac{\sqrt{u_0^2+\tau_0^2p_{\tau}(\tau_0,s_0)+\int_{\tau_0}^\tau \xi^2p_{\tau\tau}(\xi,s_0)d\xi}}{2c}\bar\partial^-\tau.
         \end{split}
     \end{equation*}
Integrating this relation along the $C_-$ characteristic gives
\begin{equation}\label{Simple_4}
    \widehat\alpha(\tau):=\alpha(x,y)=\alpha_0-\int_{\tau_0}^\tau \frac{\sqrt{u_0^2+\tau_0^2p_\tau(\tau_0,s_0)+\int_{\tau_0}^\xi h^2p_{\tau\tau}(h,s_0)dh}}{2c(\xi,s_0)}d\xi.
\end{equation}
Consequently, differentiation of \eqref{Simple_4} with respect to $\tau$ yields
\begin{equation}\label{Simple_5}
    \frac{d\alpha}{d\tau}=-\frac{\sqrt{u_0^2+\tau_0^2p_\tau(\tau_0,s_0)+\int_{\tau_0}^\tau \xi^2p_{\tau\tau}(\xi,s_0)d\xi}}{2c}<0.
\end{equation}
Since \eqref{Simple_5} shows that \(\alpha\) is a strictly decreasing function of \(\tau\), we can express the flow variables in terms of the characteristic angle. In particular, $\tau(x,y)=\widehat{\tau}(\alpha)$ and $(u, v, c)(x,y)=(\widehat{u}, \widehat{v}, \widehat{c})(\alpha)$. 

Applying the Bernoulli relation and using the incoming state $(u_0,0,c_0)$,  we obtain
\begin{equation}\label{Simple_6}
\frac{\widehat q^2}{2}+\int_{\tau_0}^{\widehat\tau} \xi\cdot p_\tau(\xi,s_0)d\xi=\frac{u^2_0}{2}.
\end{equation}
To facilitate the subsequent analysis, we decompose $(\widehat u,\widehat v)(\alpha)$ along the orthogonal directions $(\cos\alpha,\sin\alpha)$ and $(\sin\alpha,-\cos\alpha)$ as 
\begin{equation}\label{Simple_8}
    \widehat g=\widehat u \cos\alpha+\widehat v\sin\alpha, \; \widehat c=\widehat u \sin\alpha-\widehat v\cos\alpha.
\end{equation}
Accordingly, 
\begin{equation}\label{Simple_9}
    \widehat u=\widehat g \cos\alpha+\widehat c\sin\alpha, \; \widehat v=\widehat g \sin\alpha-\widehat c\cos\alpha,
\end{equation}
which immediately yields 
\begin{equation*}
    \widehat g^2+\widehat c^2=\widehat u^2+\widehat v^2.
\end{equation*}
Differentiating \eqref{Simple_9} with respect to $\alpha$ yield
\begin{equation}\label{Simple_11}
    \begin{cases}
        \displaystyle
        \frac{d\widehat u}{d\alpha}=\frac{d\widehat g}{d\alpha}\cos\alpha-\widehat g\sin\alpha+\frac{d\widehat c}{d\alpha}\sin\alpha+\widehat c\cos\alpha,\\[2mm]
        \displaystyle
        \frac{d\widehat v}{d\alpha}=\frac{d\widehat g}{d\alpha}\sin\alpha+\widehat g\cos\alpha-\frac{d\widehat c}{d\alpha}\cos\alpha+\widehat c\sin\alpha.
    \end{cases}
\end{equation}
By exploiting \eqref{Simple_11} and \eqref{Sec 3.1_1}, we obtain
\begin{equation}\label{Simple_12}
    \frac{d\widehat g}{d\alpha}=-\widehat c.
\end{equation}
Exploring \eqref{Simple_6}, \eqref{Simple_8} and \eqref{Simple_11} we have
\begin{equation}\label{Simple_13}
    \widehat g(\alpha)=(1+\kappa)\frac{d\widehat c}{d\alpha}.
\end{equation}
Combining \eqref{Simple_12} with \eqref{Simple_13}, we have
\begin{equation}\label{Simple_14}
    \frac{d^2\widehat c}{d\alpha^2}-\frac{\kappa_\tau\kappa}{(1+\kappa)\sqrt{-p_\tau(\tau,s_0)}}\left(\frac{d\widehat c}{d\alpha}\right)^2+\widehat c=0.
\end{equation}
Finally, imposing the initial conditions $\widehat c(\alpha_0)=c_0$ and $\widehat g(\alpha_0)=\sqrt{u_0^2-c_0^2}$ together with \eqref{Simple_14}, we obtain 
\begin{equation}\label{Simple_15}
\widehat c(\alpha)=c_0+\int_{\alpha_0}^\alpha \frac{1}{1+\kappa(\widehat\tau(\eta),s_0)}
\sqrt{u_0^2+\tau_0^2p_\tau(\tau_0,s_0)
+\int_{\tau_0}^{\widehat\tau(\eta)}
\xi^2p_{\tau\tau}(\xi,s_0)\,d\xi}\,d\eta.
\end{equation}
A direct consequence of \eqref{Simple_13} and \eqref{Simple_14} is that
\begin{equation}\label{Simple_16}
    \widehat g=(\kappa(\widehat\tau, s_0)+1)\widehat c_\alpha=\sqrt{u_0^2+\tau_0^2p_\tau(\tau_0,s_0)+\int_{\tau_0}^\tau\xi^2p_{\tau\tau}(\xi,s_0)d\xi}.
\end{equation}
Employing \eqref{Simple_15} and \eqref{Simple_16} into \eqref{Simple_9}, we obtain the expressions of $(\widehat u,\widehat v)$. This completes the proof.
\end{proof}
Assume $\theta=\theta(\alpha)$ denotes the flow direction angle corresponding to the characteristic parameter $\alpha$. Suppose that the relation $\theta(\widetilde{\alpha}(\xi))=-\arctan f'(\xi)$ defines a unique function $\widetilde{\alpha}=\widetilde{\alpha}(\xi)$ for $\xi\geq 0$. Then, the simple wave solution can be expressed as
\[
\begin{aligned}
(u,v,c)(x,y)
&=(\widehat u,\widehat v,\widehat c)
\bigl(\widetilde{\alpha}(\xi)\bigr), \quad s(x,y)=s_0,
\\
x&=\xi+r\cos\widetilde{\alpha}(\xi),\quad
y=-f(\xi)+r\sin\widetilde{\alpha}(\xi),
\end{aligned}
\qquad \xi\geq0,\quad r\geq0.
\]
Thus, the solution is represented by a family of straight $\mathcal C_+$ characteristic lines issuing from the lower wall $\mathcal{W}_1$. The $\mathcal{C}_-$-type centered simple wave can be defined in an analogous manner. 

The two simple wave regions are expected to come into contact at $A_0=\bigl(f(0)\cot\alpha_0,\,0\bigr)$. Let \(\mathcal{C}^{A_0}_-\) and \(\mathcal{C}^{A_0}_+\) denote the forward characteristic curves of
the \(\mathcal C_-\) and \(\mathcal C_+\) families, respectively, both emanating from point \(A_0\). We impose the geometric condition that \(\mathcal{C}^{A_0}_-\) intersects the lower boundary \(\mathcal W_1\) at a point \(\mathcal P_0\), whereas \(\mathcal{C}^{A_0}_+\) reaches the upper boundary \(\mathcal W_2\) at a point \(\mathcal Q_0\). In addition, we require the sound speed to remain positive at the intersection point \(\mathcal P_0\), that is, \(c(\mathcal P_0)>0\). This configuration is illustrated in Figure~\ref{figure2}.

On the lower wall \(\mathcal W_1\), the wall tangency condition \(\theta=-\arctan f'(x)\), together with \eqref{Sec 2.1_7}, gives
\begin{equation}\label{Sec 3.1_2}
\bar\partial^0\theta
=-\frac{f''(x)}{(1+(f'(x))^2)^{3/2}}
=\frac{\kappa(Y-X)}{2q}.
\end{equation}
Consequently, the characteristic relation yields
\begin{equation}\label{Sec 3.1_3}
\bar\partial^-c
=-\frac{2qf''(x)}
{\kappa(1+(f'(x))^2)^{3/2}}<0
\quad\text{on }\mathcal W_1.
\end{equation}
Moreover,
\begin{equation}\label{Sec 3.1_4}
c\bar\partial^+\bar\partial^-c=\frac{(\kappa+1)\bar\partial^-c\bar\partial^-c}{2\cos^2\omega}.
\end{equation}
Combining \eqref{Sec 3.1_3} and \eqref{Sec 3.1_4} gives
\begin{equation}\label{Sec 3.1_5}
    \begin{split}
        &\sup_{\widehat{A_0\mathcal{Q}_0}} \omega=\omega_0, \quad \sup_{\widehat{A_0\mathcal{Q}_0}} c=c_0, \quad 
        \inf_{\widehat{A_0\mathcal{Q}_0}} c=c(\mathcal{Q}_0)>0,\\
        & \inf_{\widehat{A_0\mathcal{Q}_0}} q=u_0, \quad  \sup_{\widehat{A_0\mathcal{Q}_0}} \bar\partial^-c<0, \quad \inf_{\widehat{A_0\mathcal{Q}_0}} \bar\partial^-c >-\infty.
    \end{split}
\end{equation}
\begin{remark}\label{remark1_3.1}
    The required characteristic configuration is readily realized when \(f(x)\equiv 0\). Furthermore, by analyzing the associated initial value problem for an ordinary differential equation, we can establish the existence of a constant \(\eta>0\), depending only on the incoming state \((u_0,0,\tau_0,s_0)\) and \(f(0)\), such that the same configuration persists whenever $0<f''(x)<\eta,\; x\geq 0$
\end{remark}


\subsection{Constants used in the analysis}\label{section 3.2}

We introduce several positive constants determined solely by the pressure law, the initial state $(u_0,0,\tau_0,s_0)$ and the geometry of the duct $\Omega$. They are subsequently 
employed in deriving the a priori $C^1$-norm estimates of the solution.

First, define
\begin{equation*}
    \tau_m=\frac{\tau_0}{2},\qquad
    s_m=\frac{s_0}{2},\qquad s_M=2s_0.
\end{equation*}
On the thermodynamic parameter region $\mathcal D$ introduced earlier, we set
\begin{equation*}
\begin{aligned}
\widehat\kappa&=\sup_{\mathcal D}|\tau\kappa_\tau|,
\qquad
L_1=\sup_{\mathcal D}
\left|\frac{p_s}{\tau p_\tau}\right|,
\qquad
L_2=\sup_{\mathcal D}
\left|\frac{p_{\tau s}}{p_\tau}\right|,
\qquad
L_3=\sup_{\mathcal D}|\kappa_s|,
\end{aligned}
\end{equation*}
Consequently, we have
\begin{equation*}
|\mathcal J|\leq \mathcal J_M c,\qquad
|\mathcal A|\leq \mathcal A_M c,\qquad
|\mathcal F|\leq \mathcal F_M c,
\end{equation*}
where
\begin{equation*}
\mathcal J_M=L_1+\frac{\kappa_M L_2}{2},
\qquad
\mathcal A_M=\frac{L_3}{\kappa_m}
+\frac{\widehat\kappa L_2}{2}.
\qquad
\qquad \mathcal F_M=\frac{L_1}{2}.
\end{equation*}
Since $c_\tau=-c/(\tau\kappa)$, integration with 
respect to $\tau$ yields
\begin{equation*}
\frac{1}{\tau}\leq C_*c^{\kappa_m},
\qquad
C_*=\frac{1}{\tau_m
\left(\min_{s\in[s_m,s_M]}c(\tau_m,s)\right)^{\kappa_m}}.
\end{equation*}
Thus, for $\chi=2+\kappa_m$, we have $\frac{c^2}{\tau}\leq C_*c^\chi.$

Let $\widehat c_m=c(\mathcal P_0)$ and $q_m=u_0/2$. We choose $c_m\in(0,\min\{\widehat c_m/2,q_m/2\}]$ sufficiently small such that
\begin{equation}\label{Sec 3.2_2}
\sup_{(\tau,s)\in\mathcal D}
\left\{
(1+\kappa(\tau,s))
\left(1-\frac{c_m^2}{q_m^2}\right)^{-1}
+\tau\kappa_\tau-\chi
\right\}
<-\frac12.
\end{equation}
Such a choice is possible in view of \eqref{kappa_condition}.

The constants used throughout the analysis are specified by
\begin{equation}\label{Sec 3.2_1}
\begin{split}
&\widehat m_1=-\sup_{\widehat{A_0\mathcal P_0}}
\bar\partial^-c,\quad
\widehat M_1=-\inf_{\widehat{A_0\mathcal P_0}}
\bar\partial^-c,\\
&M_1=2\widehat M_1,\quad
m_1=\frac{\widehat m_1}{2},\quad
\omega_M=\frac{\omega_0}{2}+\frac{\pi}{4},
\quad c_M=2c_0,\\
&\nu_1=\frac{\kappa_M+1}{\cos^2\omega_M}
+\widehat\kappa+1,\quad
m_2=\frac{m_1}{c_M^{\nu_1}},\quad
m=\frac{m_2c_m^{\nu_1-\chi}}{2},\\
&\mathcal H=
\max\left\{
\sup_{\substack{(\tau,s)\in\mathcal D,\;
\omega\in[0,\omega_M]\\
i=1,2,\;j=1,\ldots,6}}|A_{ij}|,
\sup_{\substack{(\tau,s)\in\mathcal D,\;
\omega\in[0,\omega_M]\\
i=1,2,\;k=1,2,\ldots,5}}|\widetilde A_{ik}|
\right\}+\frac{\nu_1}{\kappa_m},\\
&\mathcal N=
\max\left\{
1,\kappa_M,\kappa_M^2,
\frac{C_*}{q_m^2},
\frac{\kappa_M C_*}{q_m^2},
C_*\mathcal J_M,C_*\mathcal A_M, C_*\mathcal F_M,
C_*^2\mathcal J_M^2,
C_*^2\mathcal A_M\mathcal J_M,
\frac{C_*^2\mathcal J_M}{q_m^2}
\right\},\\
&\mathcal B_1=
1+\frac{\kappa_M L_1 c_M^2}{2}, \quad 
\mathcal M=6\mathcal N\mathcal B_1(\mathcal H+1),\\
&\varepsilon=
\min\left\{
ms_m,\,
\frac{m}{3(\mathcal M+1)},\,
\frac{m\kappa_m}{2\mathcal M},\,
\frac{m(\kappa_m-1)}{4\mathcal M}
\right\}.
\end{split}
\end{equation}


\subsection{Flow in the domains $\Omega_0, \Omega_0^1$ and  $\Omega_0^2$}

We begin by examining the initial value problem for system \eqref{Euler1}, prescribed by
\begin{equation}\label{Sec 3.3_1}
(u,v,\tau,s)(0,y)
=(u_{\rm in},v_{\rm in},\tau_{\rm in},s_{\rm in})(y),
\qquad -f(0)\leq y\leq f(0).
\end{equation}
For sufficiently small \(\varepsilon\), the corresponding classical solution exists in a closed region \(\Omega_0\). Its boundary consists of the initial segment \(x=0\), together with the forward \(\mathcal C_+\) and \(\mathcal C_-\) characteristic curves emanating from \(\mathcal P\) and \(\mathcal Q\), respectively (see Figure~\ref{figure1}). Furthermore, as \(\varepsilon\) tends to zero, the solution approaches the reference state in the \(C^1(\Omega_0)\) norm:
\begin{equation}\label{Sec 3.3_2}
\left\|(u-u_0,v,\tau-\tau_0,s-s_0)
\right\|_{C^1(\Omega_0)}
\longrightarrow 0.
\end{equation}
We then consider the evolution of the flow beyond this initial region. For this purpose, we prescribe the solution along the characteristic boundary \(\widehat{\mathcal{P}A_0}\), while imposing impermeability on the lower wall. The resulting boundary value problem takes the form
\begin{equation}\label{Sec 3.3_3}
\begin{cases}
(u,v,\tau,s)
=(u_{\widehat{\mathcal{P}A_0}},v_{\widehat{\mathcal{P}A_0}},
\tau_{\widehat{\mathcal{P}A_0}},s_{\widehat{\mathcal{P}A_0}})
&\text{on }\widehat{\mathcal{P}A_0},\\[2mm]
(u,v)\cdot\mathbf n_w=0
&\text{on }\mathcal W_1,
\end{cases}
\end{equation}
where $\displaystyle{(u_{\widehat{\mathcal{P}A_0}},v_{\widehat{\mathcal{P}A_0}},\tau_{\widehat{\mathcal{P}A_0}},s_{\widehat{\mathcal{P}A_0}})}$ denotes the flow state
along \(\widehat{\mathcal{P}A_0}\).

The local solvability of this problem follows from the classical existence and stability theory for characteristic boundary value problems for quasilinear hyperbolic systems. We state the resulting property in the following lemma.
\begin{lemma}\label{lemma_3.3_1}
For Case (I), if \(\varepsilon>0\) is sufficiently small, then the boundary value problem \eqref{Euler1}, \eqref{Sec 3.3_3} possesses a \(C^1\) solution in the region \(\Omega_0^1\). This region is enclosed by the incoming characteristic boundary, the wall \(\mathcal W_1\) and the \(\mathcal C_-\) characteristic curve issuing from \(A_0\) and terminating at \(\mathcal P_0\in\mathcal W_1\). Furthermore, the solution satisfies
\begin{equation}\label{Sec 3.3_4}
\begin{gathered}
|\nabla s(A_0)|=0,\quad
|\nabla\widehat{\mathcal B}(A_0)|=0,\\
-M_1<\inf_{\widehat{A_0\mathcal P_0}}\bar\partial^-c
\leq
\sup_{\widehat{A_0\mathcal P_0}}\bar\partial^-c<-m_1,\\
\sup_{\widehat{A_0\mathcal P_0}}\omega<\omega_M,\quad
\inf_{\widehat{A_0\mathcal P_0}}c>\frac{\hat c_m}{2}, \quad
\inf_{\widehat{A_0\mathcal P_0}}\widehat{\mathcal B} \quad
>\frac{\widehat {\mathcal B}_0}{2}, \\ 
\inf_{\widehat{A_0\mathcal P_0}}q>q_m,\quad
s_m<\inf_{\widehat{A_0\mathcal P_0}}s, \quad
\sup_{\widehat{A_0\mathcal P_0}}s<s_M, \\ 
\sup_{\widehat{A_0\mathcal P_0}}c<c_M, \quad
\sup_{\widehat{A_0\mathcal P_0}}|\delta_1|<\varepsilon,
\quad
\sup_{\widehat{A_0\mathcal P_0}}|\delta_2|<\varepsilon, \quad 
\inf_{\widehat{A_0\mathcal P_0}}\tau>\tau_m.
\end{gathered}
\end{equation}
Here \(m_1,M_1,\hat c_m,c_M,q_m,s_m,s_M\) are positive constants independent of sufficiently small \(\varepsilon\).
\end{lemma}
\begin{proof}
The solution in the region $\Omega_0^1$ is a small $C^1$-perturbation of the simple wave solution $\mathcal{R}_+$. Consequently, the characteristic quantities along the incoming boundary remain close to their corresponding values for the simple wave. 
At the point $A_0$, the continuity of the tangential derivatives across the characteristic boundaries, together with the entropy and Bernoulli transport
equations, yields
\[
|\nabla s(A_0)|=0,\qquad
|\nabla\widehat{\mathcal B}(A_0)|=0.
\]
The characteristic relations derived in \eqref{Sec 3.1_5}, combined with the estimates established for the simple wave, yield the bounds stated in the lemma \ref{lemma_3.3_1} when \(\varepsilon\) is sufficiently small. In particular, the strict negativity and boundedness of \(\bar\partial^-c\) are preserved throughout \(\widehat{A_0\mathcal P_0}\). This completes the proof.
\end{proof}
The corresponding construction on the upper side \(\Omega_0^2\) follows by symmetry. In particular, there exists a \(C^1\) solution in a region \(\Omega_0^2\), bounded by the incoming characteristic boundary, the wall \(\mathcal W_2\) and the \(\mathcal C_+\) characteristic curve joining \(A_0\)
to an intersection point \(\mathcal Q_0\in\mathcal W_2\). Along this characteristic segment, the following estimates hold:
\begin{equation}\label{Sec 3.3_5}
\begin{gathered}
|\nabla s(A_0)|=0,\quad
|\nabla\widehat{\mathcal B}(A_0)|=0,\\
-M_1<\inf_{\widehat{A_0\mathcal Q_0}}\bar\partial^+c
\leq
\sup_{\widehat{A_0\mathcal Q_0}}\bar\partial^+c<-m_1,\\
\sup_{\widehat{A_0\mathcal Q_0}}\omega<\omega_M,\quad
\inf_{\widehat{A_0\mathcal Q_0}}c>\frac{\hat c_m}{2},\quad
\inf_{\widehat{A_0\mathcal Q_0}}\widehat {\mathcal B}>
\frac{\widehat {\mathcal B}_0}{2},\\
\inf_{\widehat{A_0\mathcal Q_0}}q>q_m,\quad
s_m<\inf_{\widehat{A_0\mathcal Q_0}}s,\quad
\sup_{\widehat{A_0\mathcal Q_0}}s<s_M,\\
\sup_{\widehat{A_0\mathcal Q_0}}c<c_M,\quad
\sup_{\widehat{A_0\mathcal Q_0}}|\delta_1|<\varepsilon,\quad
\sup_{\widehat{A_0\mathcal Q_0}}|\delta_2|<\varepsilon, \quad
\inf_{\widehat{A_0\mathcal Q_0}}\tau>\tau_m.
\end{gathered}
\end{equation}
\begin{remark}\label{remark1_3.3}
Across the characteristic boundary \(\widehat{\mathcal QA_0}\), the quantities \(\bar\partial^-u\), \(\bar\partial^-v\) and \(\bar\partial^-c\) remain continuous, even though their \(\mathcal C_+\) counterparts need not be continuous. The characteristic identity in \eqref{Sec 2_10}, which is valid on either side of this curve, therefore ensures the continuity of vorticity \(\zeta\). Moreover, the continuity of \(\bar\partial^-s\), together with $\bar\partial^-s+\bar\partial^+s=0$ also gives the continuity of \(\bar\partial^+s\). The same reasoning applies across \(\widehat{\mathcal P A_0}\).
Consequently, both \(\zeta\) and \(\bar\partial^\pm s\) are continuous throughout the constructed flow regions.
\end{remark}
\begin{remark}\label{remark2_3.3}
The estimates obtained along the two characteristic boundaries \eqref{Sec 3.3_4} and \eqref{Sec 3.3_5} provide the essential starting bounds for controlling the solution in the subsequent flow regions \(\Omega_1,\Omega_1^1,\Omega_1^2,\Omega_2, \Omega_2^1,\Omega_2^2,\ldots\). In particular, these bounds play a central role in deriving a uniform a priori \(C^1\) estimate for the solution.
\end{remark}


\subsection{Flow in the domain $\Omega_1$}

We now construct the solution in the region \(\Omega_1\) by prescribing the flow state on the two characteristic boundaries \(\widehat{A_0\mathcal P_0}\) and \(\widehat{A_0\mathcal Q_0}\). More precisely, we consider system \eqref{Euler1} subject to
\begin{equation}\label{Sec 3.4_1}
\begin{cases}
(u,v,\tau,s)=
(u_{\widehat{A_0\mathcal P_0}},
v_{\widehat{A_0\mathcal P_0}},
\tau_{\widehat{A_0\mathcal P_0}},
s_{\widehat{A_0\mathcal P_0}})
&\text{on }\widehat{A_0\mathcal P_0},\\[1mm]
(u,v,\tau,s)=
(u_{\widehat{A_0\mathcal Q_0}},
v_{\widehat{A_0\mathcal Q_0}},
\tau_{\widehat{A_0\mathcal Q_0}},
s_{\widehat{A_0\mathcal Q_0}})
&\text{on }\widehat{A_0\mathcal Q_0}.
\end{cases}
\end{equation}
Here, the prescribed states are inherited from the solutions constructed in \(\Omega_0^1\) and \(\Omega_0^2\), respectively. The problem \eqref{Euler1}, \eqref{Sec 3.4_1} is a Goursat problem with the two characteristic curves meeting at \(A_0\).

Exploring \eqref{Sec 3.3_4} and \eqref{Sec 3.3_5} we get
\begin{equation*}
    \begin{split}
        &\bar\partial^+\widehat{\mathcal B}_{\widehat{A_0\mathcal{Q}_0}}(A_0)=\bar\partial^-\widehat{\mathcal B}_{\widehat{A_0\mathcal{P}_0}}(A_0)=0,\\
        & \bar\partial^+s_{\widehat{A_0\mathcal{Q}_0}}(A_0)=\bar\partial^-s_{\widehat{A_0\mathcal{P}_0}}(A_0)=0.
    \end{split}
\end{equation*}
Thus, the compatibility conditions at point $A_0$ follow. Consequently, the method of characteristics \cite{liboundaryvalue} provides a local \(C^1\) solution in a neighborhood of \(A_0\). 

Our aim is to extend this solution throughout the region \(\Omega_1\). To achieve this, we first derive a priori \(C^1\)-estimates in the region where the local solution exists. We denote such a region by \(\Omega_{1,\mathrm{loc}}\).

\begin{figure}
    \centering
    \includegraphics[width=0.3\linewidth]{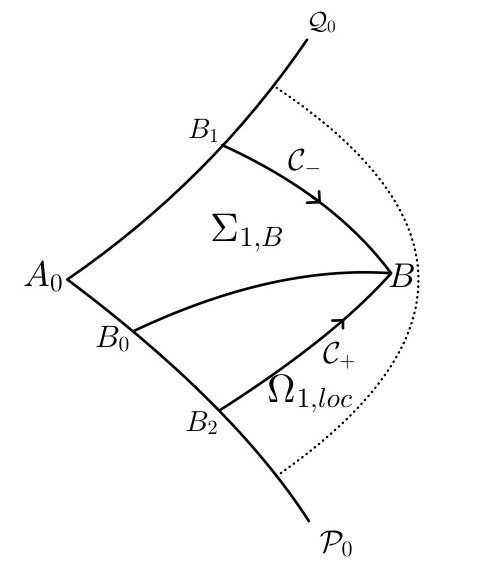}
    \caption{Geometric configuration of the regions \(\Omega_{1,\mathrm{loc}}\) and \(\Sigma_{1,B}\)}
    \label{figure4}
\end{figure}

For any point \(B\in\Omega_{1,\mathrm{loc}}\), consider the backward \(\mathcal C_-\) and \(\mathcal C_+\) characteristics through \(B\). Let their respective intersections with \(\widehat{A_0\mathcal Q_0}\) and \(\widehat{A_0\mathcal P_0}\) be denoted by \(B_1\) and \(B_2\). Similarly, the backward streamline ($\mathcal C_0$ characteristic) through $B$ intersects $\widehat{A_0B_1}\cup\widehat{A_0B_2}$ at a point $B_0$. We denote by \(\Sigma_{1,B}\) the closed region enclosed by the characteristic segments $\widehat{A_0B_1},\;\widehat{A_0B_2},\;\widehat{B_1B},\;\widehat{B_2B}$.
By construction, \(\Sigma_{1,B}\subset\Omega_{1,\mathrm{loc}}\); see Figure~\ref{figure4}. 
\begin{lemma}\label{lemma_3.4_1}
The \(C^1\) solution of the Goursat problem \eqref{Euler1}, \eqref{Sec 3.4_1} satisfies, in \(\Omega_{1,\mathrm{loc}}\),
\begin{equation}\label{Sec 3.4_2}
c>0,\qquad
|\delta_1|<\mathcal B_1\varepsilon,\qquad
|\delta_2|<\varepsilon,
\qquad
\frac{X}{c^{\chi}}<-m,\qquad
\frac{Y}{c^{\chi}}<-m,
\end{equation}
where $\chi=2+\kappa_m$ and the positive constants $m$, $\mathcal B_1$ and $\varepsilon$ are defined in Section~\ref{section 3.2}.
\end{lemma}
\begin{proof}
The prescribed data on the two characteristic boundaries provide the initial estimates for \(X\) and \(Y\). We first establish the corresponding bounds for the weighted quantities \(X/c^{\nu_1}\) and \(Y/c^{\nu_1}\).

Since \(\nu_1>\chi\), for \(c\geq c_m\) we have
\begin{equation*}
    \frac{X}{c^\chi}
=c^{\nu_1-\chi}\frac{X}{c^{\nu_1}}, \quad \frac{Y}{c^\chi}
=c^{\nu_1-\chi}\frac{Y}{c^{\nu_1}}.
\end{equation*}
Consequently, if
\begin{equation*}
    \frac{X}{c^{\nu_1}}<-\frac{m_2}{2}, \quad \frac{Y}{c^{\nu_1}}<-\frac{m_2}{2}
\end{equation*}
then
\begin{equation*}
    \begin{split}
        &\frac{X}{c^\chi} <-\frac{m_2}{2}c^{\nu_1-\chi}\leq -\frac{m_2}{2}c_m^{\nu_1-\chi}=-m,\\
        &\frac{Y}{c^\chi}<-\frac{m_2}{2}c^{\nu_1-\chi}\leq -\frac{m_2}{2}c_m^{\nu_1-\chi}=-m.
    \end{split}
\end{equation*}
On the prescribed characteristic boundaries \(\widehat{A_0\mathcal P_0}\cup\widehat{A_0\mathcal Q_0}\), the estimates established in the preceding subsection yield
\begin{equation*}
    c_m\leq \frac{\widehat c_m}{2}<\inf_{\widehat{A_0\mathcal P_0}\cup\widehat{A_0\mathcal Q_0}}c, \qquad 
    |\delta_2|<\varepsilon.
\end{equation*}
Moreover,
\begin{equation*}
    \bar\partial^+c<-m_1
    \quad\text{on }\widehat{A_0\mathcal Q_0},
    \qquad
    \bar\partial^-c<-m_1
    \quad\text{on }\widehat{A_0\mathcal P_0}.
\end{equation*}
Using \eqref{Sec 3.3_5} and \eqref{Sec 3.2_1}, we obtain on \(\widehat{A_0\mathcal Q_0}\)
\begin{equation}\label{Sec 3.4_3}
\begin{aligned}
\frac{X}{c^{\nu_1}}
&=\frac{\bar\partial^+c}{c^{\nu_1}}
-\frac{\delta_2\mathcal Jc}{\tau\kappa c^{\nu_1}}\\
&<-m_2+
\frac{\varepsilon C_*\mathcal J_M}{\kappa_m}
c_m^{\chi-\nu_1}\\
&\leq -m_2+
\frac{\varepsilon\mathcal M}{\kappa_m}
c_m^{\chi-\nu_1}
<-\frac{m_2}{2}.
\end{aligned}
\end{equation}
An analogous argument for $Y$ gives
\begin{equation}\label{Sec 3.4_4}
    \frac{Y}{c^{\nu_1}}<-\frac{m_2}{2} \quad\text{on }\widehat{A_0\mathcal P_0}.
\end{equation}
The estimate established on the characteristic boundaries provides $\left(\frac{Y}{c^{\nu_1}}\right)(A_0)<-\frac{m_2}{2}.$

We now show that this inequality remains valid along \(\widehat{A_0\mathcal Q_0}\). Suppose, to the contrary, that it fails at some point of this characteristic segment. By continuity, there must exist a first point at which $\frac{Y}{c^{\nu_1}}=-\frac{m_2}{2}.$ At this point, \eqref{Sec 2.2_21}, together with \eqref{Sec 3.2_1}, \eqref{Sec 3.3_5} and \eqref{Sec 3.4_3}, yields
\begin{equation}\label{Sec 3.4_5}
\begin{split}
c\bar\partial^+\left(\frac{Y}{c^{\nu_1}}\right)
&<\frac{1}{c^{\nu_1}}\Bigg[
\frac{(1+\kappa)XY}{2\cos^2\omega}
+\frac{(1+\kappa-\kappa\sin^22\omega)XY}
{2\cos^2\omega}
+(\tau\kappa_\tau-\nu_1)XY\\
&
+(\widehat B_{21}X+\widehat B_{22}Y)
\frac{c^2\delta_1}{\tau q^2}
+(\widehat B_{23}X+\widehat B_{24}Y)
\frac{\mathcal Jc\delta_2}{\tau}
+\widehat B_{25}\frac{\mathcal J^2c^2\delta_2^2}{\tau^2}\\
&+\widehat B_{26}
\frac{\mathcal Jc^3\delta_1\delta_2}{\tau^2q^2}
+(\widetilde A_{21}X+\widetilde A_{22}Y)
\frac{\mathcal Ac\delta_2}{\tau}
+\widetilde A_{23}
\frac{\mathcal A\mathcal Jc^2\delta_2^2}{\tau^2}+(\widetilde{A}_{24} X+\widetilde{A}_{25} Y)\frac{\mathcal F c \delta_2}{\tau}
\Bigg]\\
&<\frac{1}{c^{\nu_1}}\Bigg[
-XY
-(|\widehat B_{21}|+|\widehat B_{22}|)
\frac{Xc^2|\delta_1|}{\tau q^2}
-(|\widehat B_{23}|+|\widehat B_{24}|)
\frac{X|\mathcal J|c|\delta_2|}{\tau}
+|\widehat B_{25}|\frac{\mathcal J^2c^2\delta_2^2}{\tau^2}\\
&
+|\widehat B_{26}|
\frac{|\mathcal J|c^3|\delta_1\delta_2|}{\tau^2q^2}
-(|\widetilde A_{21}|+|\widetilde A_{22}|)
\frac{X|\mathcal A|c|\delta_2|}{\tau}
+|\widetilde A_{23}|
\frac{|\mathcal A\mathcal J|c^2\delta_2^2}{\tau^2}-(|\widetilde A_{24}|+|\widetilde A_{25}|)\frac{X|\mathcal F|c|\delta_2|}{\tau}
\Bigg]\\
&<c^{\nu_1}\Bigg[
-\frac{XY}{c^{2\nu_1}}
-2\mathcal M\varepsilon c^{\chi-\nu_1}
\frac{X}{c^{\nu_1}}
+\mathcal M\varepsilon^2c^{2(\chi-\nu_1)}
\Bigg]\\
&\leq c^{\nu_1}\Bigg[
\frac{X}{c^{\nu_1}}
\left(\frac{m_2}{2}
-2\mathcal M\varepsilon c_m^{\chi-\nu_1}\right)
+\mathcal M\varepsilon^2c_m^{2(\chi-\nu_1)}
\Bigg]\\
&<0.
\end{split}
\end{equation}
The strict negativity in \eqref{Sec 3.4_5} contradicts the assumption that the value \(-m_2/2\) is attained for the first time. Hence, the estimate $\frac{Y}{c^{\nu_1}}<-\frac{m_2}{2}$ holds throughout \(\widehat{A_0\mathcal Q_0}\). Applying the same argument to the characteristic equation for \(X\), we also obtain
\[
\frac{X}{c^{\nu_1}}<-\frac{m_2}{2}
\quad\text{on }\widehat{A_0\mathcal P_0}.
\]
We next establish that the boundary estimates for the weighted quantities \(X/c^{\nu_1}\) and \(Y/c^{\nu_1}\) persist at interior points of \(\Omega_{1,\mathrm{loc}}\).

Fix $B\in\Omega_{1,\mathrm{loc}}$ and suppose that
\[
\frac{X}{c^{\nu_1}}<-\frac{m_2}{2},
\qquad
\frac{Y}{c^{\nu_1}}<-\frac{m_2}{2},
\qquad
c\geq c_m
\quad\text{in }\Sigma_{1,B}\setminus\{B\}.
\]
We shall show that these inequalities also hold at \(B\).

From Remark \ref{remark1_3.3} the continuity of \(\delta_1\) and \(\delta_2\) across the characteristic boundaries $\widehat{A_0\mathcal{Q}_0}$ and $\widehat{A_0\mathcal{P}_0}$, together with \eqref{Sec 2.2_2}, \eqref{Sec 3.3_4} and \eqref{Sec 3.3_5}, yields
\begin{equation}\label{Sec 3.4_6}
    |\delta_2|<\varepsilon
    \quad\text{in }\Sigma_{1,B}.
\end{equation}
By the characteristic identities \eqref{Sec 2.2_7} relating \(X,Y\) to the directional derivatives of \(c\), the assumed estimates imply:
\begin{equation}\label{Sec 3.4_7}
\begin{aligned}
\frac{\bar\partial^+c}{c^{\nu_1}}
&=\frac{X}{c^{\nu_1}}
+\frac{\mathcal Jc\delta_2}{\tau\kappa c^{\nu_1}}\\
&<-\frac{m_2}{2}
+\frac{\varepsilon C_*\mathcal J_M c_m^{\chi-\nu_1}}{\kappa_m}
<-\frac{m_2}{4},\\
\frac{\bar\partial^-c}{c^{\nu_1}}
&<-\frac{m_2}{4}
\qquad\text{in }\Sigma_{1,B}\setminus\{B\}.
\end{aligned}
\end{equation}
Therefore, \eqref{Sec 2_6} and \eqref{Sec 2_8} gives 
\begin{equation}\label{Sec 3.4_8}
    \bar\partial^0c<0, \quad \bar\partial^0 \omega=\frac{\bar\omega^3\bar\partial^0  c}{c\cos\omega}\left(\kappa+\frac{1}{\bar\omega^2} \right)<0, \quad\text{in }\Sigma_{1,B}\setminus\{B\}.
\end{equation}
Meanwhile, \eqref{Sec 3.3_4} and \eqref{Sec 3.3_5} yields
\begin{equation}\label{Sec 3.4_9}
    c<c_M,\qquad q>q_m, \qquad \tau>\tau_m,\qquad s_m<s<s_M, \qquad \omega<\omega_M
    \quad\text{in }\Sigma_{1,B}.
\end{equation}
We now turn to the estimate for \(\delta_1\). Exploiting \eqref{Sec 3.3_4}, \eqref{Sec 3.3_5}, together with Remark \ref{remark1_3.3}, give $|\delta_1|<\varepsilon$ on $\widehat{A_0\mathcal{P}_0}\cup \widehat{A_0\mathcal{Q}_0}$. Hence, integrating the second equation of \eqref{Sec 2.2_2} along the streamline through \(B\) and utilizing \eqref{Sec 3.4_6}, \eqref{Sec 3.4_8} and \eqref{Sec 3.4_9} yield
\begin{equation*}
\begin{split}
|\zeta\tau(B)-\zeta\tau(B_0)|
&\leq \varepsilon\kappa_M L_1
\int_{c(B)}^{c(B_0)}c\,dc\\
&=\frac{\varepsilon\kappa_M L_1}{2}
\left(c^2(B_0)-c^2(B)\right)\\
&\leq\frac{\varepsilon\kappa_M L_1c_M^2}{2}.
\end{split}
\end{equation*}
Thus, we obtain
\begin{equation}\label{Sec 3.4_10}
    |\delta_1(B)|<\mathcal {B}_1\varepsilon.
\end{equation}
It remains to exclude the possibility that either weighted quantity reaches the level \(-m_2/2\) at \(B\). Suppose first that
\begin{equation*}
    \left(\frac{Y}{c^{\nu_1}}\right)(B)=-\frac{m_2}{2},
\qquad
\left(\frac{X}{c^{\nu_1}}\right)(B)\leq-\frac{m_2}{2}.
\end{equation*}
Then exploring second equation of \eqref{Sec 2.2_21}, \eqref{Sec 3.4_6}, \eqref{Sec 3.4_9} and the estimate in \eqref{Sec 3.4_10}, gives
\begin{equation*}
    c\bar\partial^+
\left(\frac{Y}{c^{\nu_1}}\right)(B)<0,
\end{equation*}
as demonstrated in \eqref{Sec 3.4_5}. This contradicts the assumed first attainment of the level \(-m_2/2\), since the corresponding characteristic segment lies in the region where \(Y/c^{\nu_1}<-m_2/2\).

The alternative possibility
\begin{equation*}
    \left(\frac{X}{c^{\nu_1}}\right)(B)=-\frac{m_2}{2},
\qquad
\left(\frac{Y}{c^{\nu_1}}\right)(B)\leq-\frac{m_2}{2}
\end{equation*}
is ruled out in the same manner $\displaystyle{c\bar\partial^-\left(\frac{X}{c^{\nu_1}}\right)(B)<0}$.

Hence,
\begin{equation*}
    \left(\frac{X}{c^{\nu_1}}\right)(B)<-\frac{m_2}{2},
\qquad
\left(\frac{Y}{c^{\nu_1}}\right)(B)<-\frac{m_2}{2}.
\end{equation*}
We next consider the possibility that the sound speed approaches the lower bound \(c_m\). Fix \(B\in\Omega_{1,\mathrm{loc}}\)
and assume that
\[
\frac{X}{c^\chi}<-m,\qquad
\frac{Y}{c^\chi}<-m
\quad\text{in }\Sigma_{1,B}\setminus\{B\},
\]
while \(0<c(B)<c_m\).

From the characteristic relations \eqref{Sec 2.2_7} defining \(X\) and \(Y\) and \eqref{Sec 2.2_18}, we have
\begin{equation*}
     \frac{\bar\partial^+c}{c^\chi}=\frac{X}{c^\chi}+\frac{\mathcal J\delta_2}{\tau\kappa c^{\chi-1}},\quad\frac{\bar\partial^-c}{c^\chi}=\frac{Y}{c^\chi}-\frac{\mathcal J\delta_2}{\tau\kappa c^{\chi-1}}.
\end{equation*}
Consequently, using the estimates for \(\delta_2\) and \(\mathcal J\) established previously, we obtain
\[
\frac{\bar\partial^\pm c}{c^\chi}
<-m+\frac{C_*\mathcal J_M\varepsilon}{\kappa_m}
\leq -m+\frac{\mathcal M\varepsilon}{\kappa_m}
\leq-\frac{m}{2}
\quad\text{in }\Sigma_{1,B}\setminus\{B\}.
\]
Together with the estimates established in the preceding part of the proof,
this gives
\begin{equation*}
    q(B)>q_m,\qquad \omega(B)<\omega_M, \qquad \tau(B)>\tau_m,\qquad s_m<s(B)<s_M, \qquad |\delta_2(B)|<\varepsilon,\qquad |\delta_1(B)|<\mathcal B_1\varepsilon.
\end{equation*}
Since $0<c<c_m$ and $q>q_m$, it follows from \eqref{Sec 3.4_9} that
\begin{equation}\label{Sec 3.4_11}
\begin{split}
\frac{\kappa+1}{\cos^2\omega}+\tau\kappa_\tau-\chi
&=(\kappa+1)\left(1-\frac{c^2}{q^2}\right)^{-1}
+\tau\kappa_\tau-\chi\\
&<(\kappa+1)\left(1-\frac{c_m^2}{q_m^2}\right)^{-1}
+\tau\kappa_\tau-\chi\\
&<-\frac12,
\end{split}
\end{equation}
where we have used the choice of $c_m$ in \eqref{Sec 3.2_2}.

Suppose
\[
\left(\frac{X}{c^\chi}\right)(B)=-m
\quad\text{and}\quad \left(\frac{Y}{c^\chi}\right)(B)\leq -m.
\]
The relations \eqref{Sec 3.4_11} and the first equation of \eqref{Sec 2.2_21} then yield
\begin{equation}\label{Sec 3.4_12}
\begin{split}
c\bar\partial^-\left(\frac{X}{c^\chi}\right)
&\leq \frac{1}{c^\chi}\Bigg[
\frac{(1+\kappa)XY}{2\cos^2\omega}
+\frac{XY}{2\cos^2\omega}
\left(1+\kappa-\kappa\sin^22\omega\right)
+(\tau\kappa_\tau-\chi)XY\\
&
+(\widehat B_{11}X+\widehat B_{12}Y)
\frac{c^2\delta_1}{\tau q^2}
+(\widehat B_{13}X+\widehat B_{14}Y)
\frac{\mathcal Jc\delta_2}{\tau}
+\frac{\mathcal J^2c^2\delta_2^2 \widehat B_{15}}{\tau^2}
+\frac{\mathcal Jc^3\delta_1\delta_2 \widehat B_{16}}{\tau^2q^2}\\
&+(\widetilde A_{11}X+\widetilde A_{12}Y)
\frac{\mathcal Ac\delta_2}{\tau}
+\frac{\mathcal A\mathcal Jc^2\delta_2^2 \widetilde A_{13}}{\tau^2}
+(\widetilde A_{14}X+\widetilde A_{15}Y)\frac{\mathcal F c \delta_2}{\tau}
\Bigg]\\
&<\frac{1}{c^\chi}\Bigg[
-\frac{XY}{2}
-(|\widehat B_{11}|+|\widehat B_{12}|)
\frac{Yc^2|\delta_1|}{\tau q^2}
-(|\widehat B_{13}|+|\widehat B_{14}|)
\frac{Y|\mathcal J|c|\delta_2|}{\tau}
+|\widehat B_{15}|
\frac{\mathcal J^2c^2\delta_2^2}{\tau^2}\\
&
+|\widehat B_{16}|
\frac{|\mathcal J|c^3|\delta_1\delta_2|}{\tau^2q^2}
-(|\widetilde A_{11}|+|\widetilde A_{12}|)
\frac{Y|\mathcal A|c|\delta_2|}{\tau}
+|\widetilde A_{13}|
\frac{|\mathcal A\mathcal J|c^2\delta_2^2}{\tau^2}
-(|\widetilde A_{14}|+|\widetilde A_{15}|)\frac{Y|\mathcal F| c |\delta_2|}{\tau}
\Bigg]\\
&<c^\chi\Bigg[
-\frac{XY}{2c^{2\chi}}
-\frac{3\mathcal M\varepsilon Y}{2c^\chi}
+\mathcal M\varepsilon^2
\Bigg]=c^\chi\Bigg[
\frac{Y}{c^\chi}
\left(\frac{m}{2}
-\frac{3\mathcal M\varepsilon}{2}\right)
+\mathcal M\varepsilon^2
\Bigg]\\
&\leq c^\chi\left[
-\frac{m^2}{2(\mathcal M+1)}
+\frac{\mathcal M m^2}{9(\mathcal M+1)^2}
\right]\\
&<0\qquad\text{at }B.
\end{split}
\end{equation}
The assumption at $B$ is therefore absurd, since $\frac{X}{c^\chi}<-m$ along $\widehat{B_1B}\setminus\{B\}$.

An analogous argument, using the second equation of \eqref{Sec 2.2_21}, rules out the possibility that
\[
\left(\frac{Y}{c^\chi}\right)(B)=-m,
\qquad
\left(\frac{X}{c^\chi}\right)(B)\leq -m.
\]
Consequently, we conclude that
\[
\left(\frac{X}{c^\chi}\right)(B)<-m,
\qquad
\left(\frac{Y}{c^\chi}\right)(B)<-m.
\]
We now establish that \(c(B)>0\) for every \(B\in\Omega_{1,\mathrm{loc}}\), provided that \(c>0\) throughout \(\Sigma_{1,B}\setminus\{B\}\).

\begin{figure}
    \centering
    \includegraphics[width=0.4\linewidth]{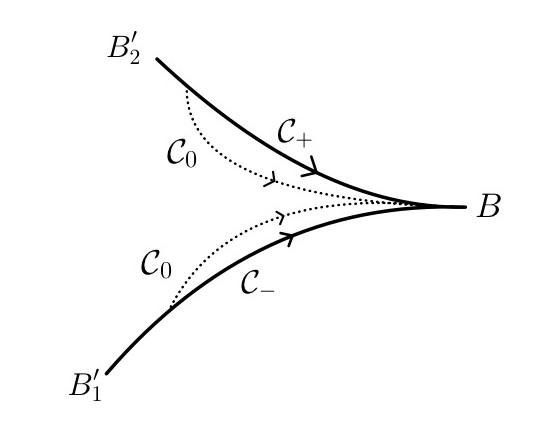}
    \caption{A vacuum point that cannot be attained}
    \label{figure5}
\end{figure}

By the estimates obtained in the preceding steps and continuity, we have, in \(\Sigma_{1,B}\setminus\{B\}\),
\begin{equation}\label{Sec 3.4_13}
    |\delta_1|<\mathcal B_1\varepsilon,\quad
|\delta_2|<\varepsilon,\quad
\frac{X}{c^\chi}<-m,\quad
\frac{Y}{c^\chi}<-m, \quad
\frac{\bar\partial^\pm c}{c^\chi}<-\frac{m}{2}.
\end{equation}
Since $\displaystyle{\varepsilon\leq\frac{m(\kappa_m-1)}{4\mathcal M}}$, there exists $\omega_s>0$ such that, whenever $\omega<\omega_s$,
\begin{equation}\label{Sec 3.4_14}
    (1+\kappa)
\left(
\frac{\kappa-1}{\kappa+1}\cos^2 \omega-\bar\omega^2
\right)\frac{m}{2}
-\frac{\mathcal M\varepsilon}{2}>0.
\end{equation}
Suppose, to the contrary, that \(c(B)=0\). Since
\[
\omega=\arcsin\frac{c}{q}
\quad\text{and}\quad q\geq q_m,
\]
we obtain \(\omega(B)=0\). Consequently, there exist a point \({B}'_2\in\widehat{B_2B}\) and \({B}'_1\in\widehat{B_1B}\) such that \(\omega<\omega_s\) along \(\widehat{ {B}'_2B}\) and \(\widehat{{ {B}'_1}B}\). Hence, by \eqref{Sec 2.1_7}, \eqref{Sec 3.4_13} and \eqref{Sec 3.4_14},
\begin{equation}\label{Sec 3.4_15}
\begin{split}
c\bar\partial^+\alpha
&=\tan\omega\Bigg[
-(1+\kappa)
\left(\frac{(\kappa-1)\cos^2\omega}{1+\kappa}
-\bar\omega^2\right)\bar\partial^+c
-\zeta\bar\omega^2
+\mathcal J\cos(2\omega)\bar\partial^+s
\Bigg]\\
&>c^\chi\tan\omega \Bigg[
(1+\kappa)
\left(\frac{(\kappa-1)\cos^2\omega}{1+\kappa}
-\bar\omega^2\right)\frac{m}{2}
-\frac{C_*\mathcal B_1\varepsilon}{q_m^2}
-C_*\mathcal J_M\varepsilon
\Bigg]\\
&\geq c^\chi\tan\omega\Bigg[
(1+\kappa)
\left(\frac{(\kappa-1)\cos^2\omega}{1+\kappa}
-\bar\omega^2\right)\frac{m}{2}
-\frac{\mathcal M\varepsilon}{2}
\Bigg]\\
&>0.
\end{split}
\end{equation}
Likewise, \eqref{Sec 2.1_7} gives $c\bar\partial^-\beta<0$ along $\widehat{B_1'B}\setminus\{B\}$. Since
\[
\alpha(B)-\beta(B)=2\omega(B)=0,
\]
the forward \(\mathcal{C}^0\)-characteristic curves originating from points on
\(\widehat{ {B}'_2B}\) and \(\widehat{{ {B}'_1}B}\), respectively, intersect at \(B\), as
depicted in Figure~\ref{figure5}. This contradicts the conservation of mass, since
a stream tube carrying a positive mass flux cannot collapse to a single point; see \cite{chen2010}.

The preceding estimates, together with the continuity argument, complete the proof of Lemma~\ref{lemma_3.4_1}.
\end{proof}
\begin{remark}\label{remark_3.4_1}
The estimates established in Lemma~\ref{lemma_3.4_1} yield the following bounds for the classical solution of the Goursat problem \eqref{Euler1} and \eqref{Sec 3.4_1}:
\begin{equation}\label{Sec 3.4_16}
\begin{split}
    &\tau>\tau_m, \quad 0<c<c_M, \quad s_m<s<s_M,\quad q>q_m,\quad\widehat{\mathcal B}>\frac{\widehat {\mathcal{B}_0}}{2},\quad 0<\omega<\omega_M,\\
    & \frac{\bar\partial^\pm c}{c^\chi}<-\frac{m}{2}, \qquad \frac{X}{c^\chi}<-m,\qquad \frac{Y}{c^\chi}<-m, \qquad |\delta_1|<\mathcal B_1\varepsilon, \qquad |\delta_2|<\varepsilon.
\end{split}
\end{equation}
\end{remark}
\begin{remark}\label{remark_3.4_2}
The stronger characteristic estimates obtained in the proof of Lemma~\ref{lemma_3.4_1} also give
\begin{equation}\label{Sec 3.4_17}
    \frac{X}{c^{\nu_1}}<-\frac{m_2}{2},\qquad
\frac{Y}{c^{\nu_1}}<-\frac{m_2}{2},
\qquad \text{whenever } c\geq c_m.
\end{equation}
\end{remark}
\begin{lemma}\label{lemma_3.4_2}
The solution corresponding to the Goursat problem \eqref{Euler1}, \eqref{Sec 3.4_1} obeys the bounds
\begin{equation}\label{Sec 3.4_18}
X>-M_1-\frac{C_*\mathcal J_M\varepsilon c_M^\chi}{\kappa_m},
\qquad
Y>-M_1-\frac{C_*\mathcal J_M\varepsilon c_M^\chi}{\kappa_m}.
\end{equation}
\end{lemma}
\begin{proof}
The boundary conditions \eqref{Sec 3.3_4} and \eqref{Sec 3.3_5} directly yield
\begin{equation}\label{Sec 3.4_19}
\left.X\right|_{\widehat{A_0\mathcal{Q}_0}}
>-M_1-\frac{C_*\mathcal J_M\varepsilon c_M^\chi}{\kappa_m},
\qquad
\left.Y\right|_{\widehat{A_0\mathcal{P}_0}}
>-M_1-\frac{C_*\mathcal J_M\varepsilon c_M^\chi}{\kappa_m}.
\end{equation}    
The first equation of \eqref{Sec 2.2_20} gives
\begin{equation}\label{Sec 3.4_20}
\begin{split}
c\bar\partial^-X
&=\frac{(1+\kappa)X^2}{2\cos^2\omega}
+\frac{XY}{2\cos^2\omega}
\left(1+\kappa-\kappa\sin^22\omega\right)
+\tau\kappa_\tau XY
+(A_{11}X+A_{12}Y)
\frac{c^2\delta_1}{\tau q^2}\\
&\hspace{6mm}+(A_{13}X+A_{14}Y)
\frac{\mathcal Jc\delta_2}{\tau}
+\frac{\mathcal J^2c^2\delta_2^2 A_{15}}{\tau^2}
+\frac{\mathcal Jc^3\delta_1\delta_2 A_{16}}{\tau^2q^2}
+(\widetilde A_{11}X+\widetilde A_{12}Y)
\frac{\mathcal Ac\delta_2}{\tau}\\
&\hspace{6mm}+\frac{\mathcal A\mathcal Jc^2\delta_2^2 \widetilde A_{13}}{\tau^2}
+(\widetilde A_{14}X+\widetilde A_{15}Y)
\frac{\mathcal Fc\delta_2}{\tau}\\
&>\frac{XY}{2\cos^2\omega}
+(A_{11}X+A_{12}Y)
\frac{c^2\delta_1}{\tau q^2}
+(A_{13}X+A_{14}Y)
\frac{\mathcal Jc\delta_2}{\tau}
+\frac{\mathcal J^2c^2\delta_2^2 A_{15}}{\tau^2}
+\frac{\mathcal Jc^3\delta_1\delta_2 A_{16}}{\tau^2q^2}\\
&\hspace{6mm}+(\widetilde A_{11}X+\widetilde A_{12}Y)
\frac{\mathcal Ac\delta_2}{\tau}
+\frac{\mathcal A\mathcal Jc^2\delta_2^2 \widetilde A_{13}}{\tau^2}
+(\widetilde A_{14}X+\widetilde A_{15}Y)
\frac{\mathcal Fc\delta_2}{\tau}\\
&>\frac{c^{2\chi}}{2\cos^2\omega}
\Bigg[
\frac{XY}{c^{2\chi}}
+\frac{3\mathcal M\varepsilon}{2}
\left(\frac{X}{c^\chi}+\frac{Y}{c^\chi}\right)
-2\mathcal M\varepsilon^2
\Bigg]\\
&\geq\frac{c^{2\chi}}{2\cos^2\omega}
\Bigg[
\left(\frac{X}{c^\chi}+\frac{Y}{c^\chi}\right)
\left(-\frac{m}{2}
+\frac{3\mathcal M\varepsilon}{2}\right)
-2\mathcal M\varepsilon^2
\Bigg]\\
&>0.
\end{split}
\end{equation}
Combining \eqref{Sec 3.4_19} and \eqref{Sec 3.4_20}, we obtain
\[
X>-M_1-\frac{C_*\mathcal J_M\varepsilon c_M^\chi}{\kappa_m}.
\]
In the same manner, the second equation of
\eqref{Sec 2.2_20}, combined with \eqref{Sec 3.4_19},
yields
\[
Y>-M_1-\frac{C_*\mathcal J_M\varepsilon c_M^\chi}{\kappa_m}.
\]
This completes the proof of Lemma~\ref{lemma_3.4_2}.
\end{proof}
The estimates in Lemmas~\ref{lemma_3.4_1} and \ref{lemma_3.4_2}, together with \eqref{Sec 2_8} and \eqref{Sec 2.1_8}, provide a uniform a priori \(C^1\)-bound for the solution. Consequently, the local solution can be extended, by the standard continuity argument (see \cite{MR1291392}), throughout the corresponding determinate region of the Goursat problem. We state this result in the following lemma.
\begin{lemma}\label{lemma_3.4_3}
There exists a global classical solution to the Goursat problem \eqref{Euler1}, \eqref{Sec 3.4_1} in the region \(\Omega_1\), bounded by \(\widehat{A_0\mathcal{Q}_0}\), \(\widehat{A_0\mathcal{P}_0}\), the forward \(\mathcal{C}^-\)-characteristic curve issuing from \(\mathcal{Q}_0\) and the forward \(\mathcal{C}^+\) characteristic curve issuing from \(\mathcal{P}_0\). Furthermore, this solution satisfies the estimates
\eqref{Sec 3.4_16} and \eqref{Sec 3.4_17}.
\end{lemma}


\subsection{Flow in the domains $\Omega_1^1$ and $\Omega_1^2$}

We now construct the solution in the regions $\Omega_1^1$ and $\Omega_1^2$. To this end, we consider the system \eqref{Euler1} subject to the boundary data
\begin{equation}\label{Sec 3.5_1}
   \begin{cases}
       (u,v,\tau,s)
        =(u_{\mathcal{P}_0}^+, v_{\mathcal{P}_0}^+,\tau_{\mathcal{P}_0}^+,s_{\mathcal{P}_0}^+)(x,y),
          &\text{on } \mathcal{C}^{\mathcal{P}_0}_+,\\[2mm] 
          (u,v)\cdot\mathbf n_w=0, &\text{on } \mathcal{W}_1,
    \end{cases}
\end{equation}
where \((u_{\mathcal{P}_0}^+,v_{\mathcal{P}_0}^+,\tau_{\mathcal{P}_0}^+,s_{\mathcal{P}_0}^+)(x,y)\) denotes the flow state prescribed along \(\mathcal{C}^{\mathcal{P}_0}_+\).

A local \(C^1\) solution to the boundary value problem \eqref{Euler1}, \eqref{Sec 3.5_1} can be obtained by the method of characteristics; see, for instance, \cite{chen2014}. To continue this solution throughout \(\Omega_1^1\), we first derive suitable a priori \(C^1\)-estimates. Suppose that a classical solution exists in a region \(\Omega_{1,\mathrm{loc}}^1\). For any \(B\in\Omega_{1,\mathrm{loc}}^1\), including points on \(\mathcal{W}_1\), the backward \(\mathcal{C}_-\) and \(\mathcal{C}_+\)-characteristic curves through \(B\) remain inside \(\Omega_{1,\mathrm{loc}}^1\) until they reach \(\mathcal{C}^{\mathcal{P}_0}_+\) and \(\mathcal{W}_1\), respectively, at points denoted by \(B_1\) and \(B_2\). 

\begin{figure}
    \centering
    \includegraphics[width=0.5\linewidth]{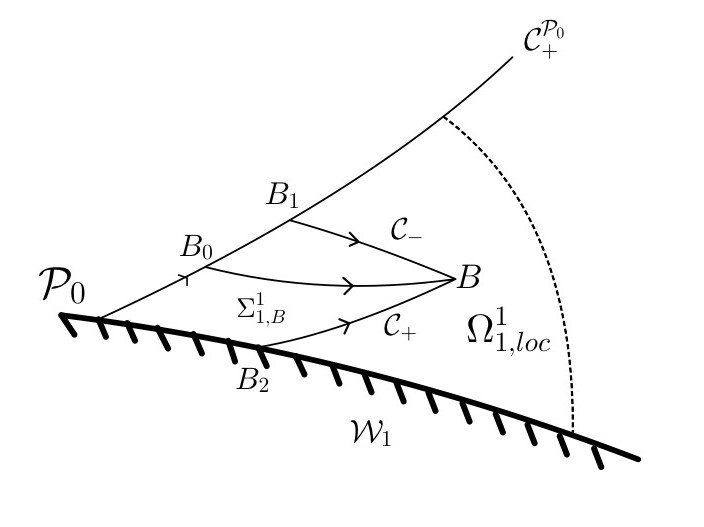}
    \caption{Geometric representation of the regions \(\Omega_{1,\mathrm{loc}}^{1}\) and \(\Sigma_{1,B}^{1}\)}
    \label{figure6}
\end{figure}

When \(B\notin \mathcal{W}_1\), let \(\Sigma_{1,B}^1\) denote the closed region enclosed by \(\widehat{B_1B}\), \(\widehat{B_2B}\), \(\widehat{\mathcal{P}_0B_1}\) and \(\widehat{\mathcal{P}_0B_2}\).
For \(B\in \mathcal{W}_1\), define \(\Sigma_{1,B}^1\) as the closed region bounded by
\(\widehat{B_1B}\), \(\widehat{\mathcal{P}_0B_1}\) and \(\widehat{\mathcal{P}_0B_2}\).
In either case,
\[
\Sigma_{1,B}^1\subset\Omega_{1,\mathrm{loc}}^1.
\]
The geometry of these regions is illustrated in Figure~\ref{figure6}.
\begin{lemma}\label{lemma 3.5_1} 
The classical solution of the boundary value problem
\eqref{Euler1}, \eqref{Sec 3.5_1} obeys the following estimates
\[
\frac{X}{c^\chi}<-m,\qquad
\frac{Y}{c^\chi}<-m
\quad\text{in }\Omega_{1,\mathrm{loc}}^1
\text{ wherever }c>0
\]
and
\[
c>0
\quad\text{in }\Omega_{1,\mathrm{loc}}^1\setminus \mathcal{W}_1.
\]
\end{lemma}
\begin{proof}
By Remark~\ref{remark_3.4_1} and Remark \ref{remark_3.4_2} along \(\mathcal{C}^{\mathcal{P}_0}_+\) we have
\begin{equation}\label{Sec 3.5_2}
    \frac{X}{c^{\nu_1}}<-\frac{m_2}{2}
    \quad\text{if }c\geq c_m,
    \qquad
    \frac{X}{c^\chi}<-m
     \quad\text{if }c>0.
\end{equation}
Using \eqref{Sec 3.1_2}
\begin{equation}\label{Sec 3.5_3}
    Y-X = \frac{2q\bar\partial^0\theta}{\kappa}=-\frac{2qf''(x)}{\kappa(1+(f'(x))^2)^{3/2}} \quad \text{on } \mathcal{W}_1.
\end{equation}
Therefore, \eqref{Sec 3.5_3} gives
\begin{equation*}
    Y(\mathcal{P}_0)=X(\mathcal{P}_0)-\frac{2qf''(x)}{\kappa(1+(f'(x))^2)^{3/2}}<X(\mathcal{P}_0).
\end{equation*}
Thus, we obtain
\begin{equation}\label{Sec 3.5_4}
    \left(\frac{Y}{c^{\nu_1}}\right)(\mathcal{P}_0)<-\frac{m_2}{2}\quad\text{if }c(\mathcal{P}_0)\geq c_m, \qquad
    \left(\frac{Y}{c^{\chi}}\right)(\mathcal{P}_0)<-m\quad\text{if }c(\mathcal{P}_0)>0.
\end{equation}
Suppose that, at some point of \(\mathcal{C}^{\mathcal{P}_0}_+\) where
\(c\geq c_m\), we have $\displaystyle{\frac{Y}{c^{\nu_1}}=-\frac{m_2}{2}}$. Using the second equation of \eqref{Sec 2.2_21}, together with the estimate established in the argument leading to \eqref{Sec 3.4_5}, gives
\[
c\bar\partial^+\left(\frac{Y}{c^{\nu_1}}\right)<0.
\]
Likewise, if $0<c<c_m$ and $\displaystyle{\frac{Y}{c^\chi}=-m}$,
the second equation of \eqref{Sec 2.2_21}, using an argument analogous to that in \eqref{Sec 3.4_12}, yields
\[
c\bar\partial^+\left(\frac{Y}{c^\chi}\right)<0.
\]
Hence, exploring \eqref{Sec 3.5_4}, $\bar\partial^\pm c<0$ and by continuity argument, we obtain along \(\mathcal{C}^{\mathcal{P}_0}_+\)
\begin{equation}\label{Sec 3.5_5}
    \frac{Y}{c^{\nu_1}}<-\frac{m_2}{2}
   \quad\text{if }c\geq c_m,
    \qquad
    \frac{Y}{c^\chi}<-m
    \quad\text{if }c>0.
\end{equation}
Suppose that, for some \(B\in\Omega_{1,\mathrm{loc}}^1\),
\[
\frac{X}{c^{\nu_1}}<-\frac{m_2}{2},
\qquad
\frac{Y}{c^{\nu_1}}<-\frac{m_2}{2},
\qquad
c\geq c_m
\quad\text{in }\Sigma_{1,B}^1\setminus\{B\}.
\]
The backward streamline through \(B\) meets \(\widehat{\mathcal{P}A_0}\) at a
point \(B_0'\). Utilizing Remark \ref{remark1_3.3} we get the continuity of \(\delta_1\) and \(\delta_2\) across \(\mathcal{C}_+^{\mathcal P_0}\) and the estimates established in Lemma~\ref{lemma_3.4_1} as displayed in \eqref{Sec 3.4_6}-\eqref{Sec 3.4_10} we get
\[
s_m<s<s_M,\quad c<c_M,\quad q>q_m,\quad
0<\omega<\omega_M,\quad \tau>\tau_m,\quad s_m<s<s_M,\quad
|\delta_2|<\varepsilon,\quad
|\delta_1|<\mathcal B_1\varepsilon.
\]
If
\[
\left(\frac{X}{c^{\nu_1}}\right)(B)=-\frac{m_2}{2},
\qquad
\left(\frac{Y}{c^{\nu_1}}\right)(B)\leq-\frac{m_2}{2},
\]
then it gives
\[
\bar\partial^-\left(\frac{X}{c^{\nu_1}}\right)(B)<0 \qquad\text{at } B.
\]
The proof of this can be derived in a similar way as in \eqref{Sec 3.4_5}. This contradicts the fact that $\displaystyle{\frac{X}{c^{\nu_1}}<-\frac{m_2}{2}}$ in $\Sigma^1_{1, B}\setminus\{B\}$.

On the other hand, if
\[
\left(\frac{Y}{c^{\nu_1}}\right)(B)=-\frac{m_2}{2},
\qquad
\left(\frac{X}{c^{\nu_1}}\right)(B)\leq-\frac{m_2}{2},
\]
then $f''>0$ together with \eqref{Sec 3.5_3} shows that \(B\notin \mathcal{W}_1\). Thus $\widehat{B_2B}$ exists. Exploiting the second equation of \eqref{Sec 2.2_21} we obtain $\displaystyle{\bar\partial^+\left(\frac{Y}{c^{\nu_1}}\right)(B)<0,}$ which contradicts the fact that $\displaystyle{\frac{Y}{c^{\nu_1}}<-\frac{m_2}{2}}$
along $\widehat{B_2B}\setminus\{B\}$.

Therefore,
\[
\left(\frac{X}{c^{\nu_1}}\right)(B)<-\frac{m_2}{2},
\qquad
\left(\frac{Y}{c^{\nu_1}}\right)(B)<-\frac{m_2}{2}.
\]
Following the argument used in the proof of Lemma~\ref{lemma_3.4_1}, together with \eqref{Sec 3.5_3}, we obtain that if
\[
\frac{X}{c^\chi}<-m,\qquad
\frac{Y}{c^\chi}<-m,\qquad c>0
\]
in $\Sigma_{1,B}^1\setminus\{B\}$ and
$0<c(B)<c_m$, then
\[
\left(\frac{X}{c^\chi}\right)(B)<-m,\qquad
\left(\frac{Y}{c^\chi}\right)(B)<-m.
\]
As displayed in the last part of the proof of Lemma \ref{lemma_3.4_1} we can prove that for any point $B\in \Omega^1_{1,\mathrm{loc}}\setminus\mathcal{W}_1$, if $c>0$ in $\Sigma^1_{1, B}\setminus \{B\}$ then $c(B)>0$.

Consequently, the continuity argument proves Lemma \ref{lemma 3.5_1}.
\end{proof}
\begin{remark}\label{remark_3.6}
The classical solution of the problem
\eqref{Euler1}, \eqref{Sec 3.5_1} also satisfies the estimates
\eqref{Sec 3.4_16} and \eqref{Sec 3.4_17}.
\end{remark}
\begin{lemma}\label{lemma 3.5_2}
Suppose that
\[
M_2:=\sup_{x\geq 0}
\left\{
\frac{f''(x)}{(1+[f'(x)]^2)^{3/2}}
\right\},
\qquad
q_M:=
\left[
2\sup_{|y|\leq f(0)}\mathcal B(0,y)
+2\sup_{(\tau,s)\in\mathcal D}
\left|
\int_{\tau_0}^{\tau}\xi p_\tau(\xi,s)\,d\xi
\right|
\right]^{1/2}.
\]
Then the classical solution of the problem \eqref{Euler1}, \eqref{Sec 3.5_1} admits
\[
X>-M_1-\frac{2q_M M_2}{\kappa_m}
-\frac{C_*\mathcal J_M\varepsilon c_M^\chi}{\kappa_m},
\qquad
Y>-M_1-\frac{2q_M M_2}{\kappa_m}
-\frac{C_*\mathcal J_M\varepsilon c_M^\chi}{\kappa_m}.
\]
\end{lemma}
\begin{proof}
The characteristic relations established in \eqref{Sec 3.4_16}
together with the argument in \eqref{Sec 3.4_20}, yield 
\begin{equation}\label{Sec 3.5_6}
    \bar\partial^-X>0,\qquad
    \bar\partial^+Y>0.
\end{equation}
Moreover, Lemma~\ref{lemma_3.4_2} gives
\[
X>-M_1-\frac{C_*\mathcal J_M\varepsilon c_M^\chi}{\kappa_m}
\quad\text{on }\mathcal{C}^{\mathcal{P}_0}_+.
\]
\begin{figure}
    \centering
    \includegraphics[width=0.8\linewidth]{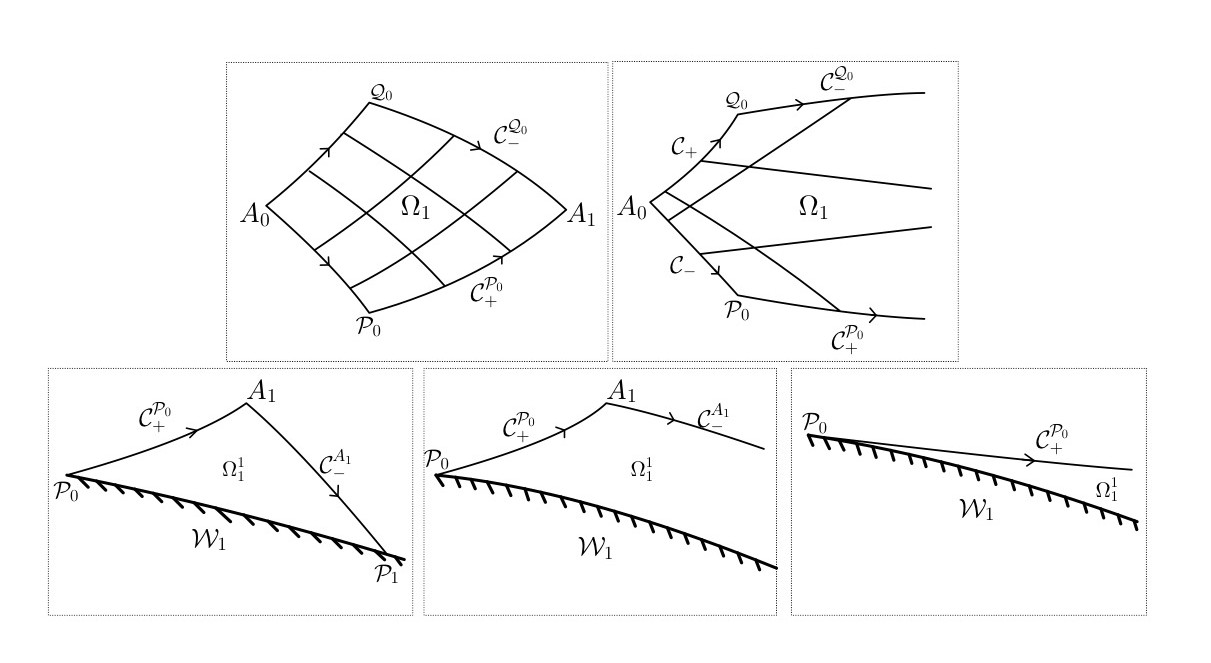}
    \caption{Geometric regions \(\Omega_1\) and \(\Omega_1^1\) within the duct}
    \label{figure7}
\end{figure}
Consequently, using \eqref{Sec 3.5_6}, we obtain
\begin{equation}\label{Sec 3.5_7}
X>-M_1-\frac{C_*\mathcal J_M\varepsilon c_M^\chi}{\kappa_m}.
\end{equation}
On the wall $\mathcal W_1$, the Bernoulli relation 
\eqref{Sec 2_8} and the definition of $q_M$ imply 
$q\leq q_M$. Hence, combining \eqref{Sec 3.5_3} 
and \eqref{Sec 3.5_7}, we obtain
\[
Y=X-\frac{2qf''(x)}{\kappa(1+[f'(x)]^2)^{3/2}}
>-M_1-\frac{2q_M M_2}{\kappa_m}
-\frac{C_*\mathcal J_M\varepsilon c_M^\chi}{\kappa_m}
\quad\text{on }\mathcal W_1.
\]
Therefore, \eqref{Sec 3.5_6} yields
\[
Y>-M_1-\frac{2q_M M_2}{\kappa_m}
-\frac{C_*\mathcal J_M\varepsilon c_M^\chi}{\kappa_m}.
\]
Combining the estimates for $X$ and $Y$ completes the proof.
\end{proof}
The estimates obtained in Lemmas~\ref{lemma 3.5_1} and \ref{lemma 3.5_2}, together with the relations \eqref{Sec 2_8} and \eqref{Sec 2.1_8}, provide a uniform a priori \(C^1\)-bound for the solution. The local existence result and the standard continuation argument (see, e.g., \cite{MR1291392, chen2014}) therefore ensure that the solution extends to the entire region \(\Omega_1^1\). This yields the following result.
\begin{lemma}\label{lemma 3.5_3}
The boundary value problem \eqref{Euler1}, \eqref{Sec 3.5_1} admits a global \(C^1\)-solution in
\(\Omega_1^1\), as illustrated in Figure~\ref{figure7}. Furthermore, the solution satisfies the estimates \eqref{Sec 3.4_16} and
\eqref{Sec 3.4_17}.
\end{lemma}
By applying the same argument, we obtain a solution in \(\Omega_1^2\), as depicted in Figure~\ref{figure1}.


\subsection{Global solution of the boundary value problem}

The construction can now be continued by alternating between Goursat problems and slip boundary problems. In this way, we obtain solutions successively in
\[
\Omega_1,\quad \Omega_1^1,\quad \Omega_1^2,
\quad \Omega_2,\quad \Omega_2^1,\quad \Omega_2^2,
\quad \ldots,
\]
as illustrated in Figure~\ref{figure1}. The estimates established in \eqref{Sec 3.4_16} and \eqref{Sec 3.4_17} remain valid in each of these regions. It remains to determine whether finitely many such regions suffice to cover the entire domain \(\Omega\). We show below that this is indeed the case, by proving that the successive construction terminates after a finite number
of Goursat and slip boundary problems.

By the Bernoulli relation, we have
\[
\sin^2\omega
=\frac{c^2}{2\mathcal B-2\displaystyle\int_{\tau_0}^{\tau}
\xi p_\tau(\xi,s)\,d\xi}
\leq \frac{c^2}{q_m^2}.
\]
Consequently, $\omega$ tends to zero uniformly as $c$ approaches zero. Since
\[
(\kappa_m-1)m-\mathcal M\varepsilon>0,
\]
there exists a constant
\[
0<c_g<
\frac{q_m\arctan f'(x_{\mathcal P_0})}
{9(\kappa_M-1)}
\]
such that, whenever $0<c<c_g$,
\begin{equation}\label{Sec 3.6_1}
(1+\kappa)
\left(
\frac{\kappa-1}{\kappa+1}\cos^2\omega
-\sin^2\omega
\right)\frac{m}{2}
-\frac{\mathcal M\varepsilon}{2}>0.
\end{equation}
Furthermore, the Mach angle satisfies
\begin{equation}\label{Sec 3.6_2}
    \omega<
\min\left\{
\frac{1}{3}\arctan f'(x_{\mathcal{P}_0}),\frac{\pi}{3}
\right\},
\end{equation}
where $x_{\mathcal{P}_0}$ represents the abscissa of the point ${\mathcal{P}_0}$.
\begin{figure}
    \centering
    \includegraphics[width=0.6\linewidth]{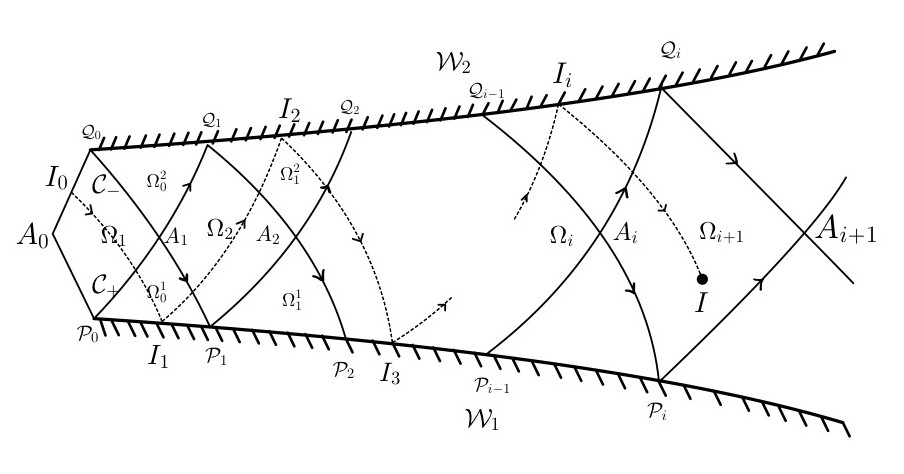}
    \caption{Characteristic structure of successive Goursat regions $\Omega_i$.}
    \label{figure8_a}
\end{figure}

Assume, for contradiction, that the construction generates infinitely many Goursat regions \(\Omega_i\), \(i\geq1\). Each \(\Omega_i\) is bounded by the characteristic segments
\(\widehat{{A}_{i-1}\mathcal{P}_{i-1}}\), \(\widehat{{A}_{i-1}\mathcal{Q}_{i-1}}\),
\(\widehat{\mathcal{P}_{i-1}{A}_i}\) and \(\widehat{\mathcal{Q}_{i-1}{A}_i}\),
as illustrated in Figure~\ref{figure8_a}.

For any \(I\in\Omega_{i+1}\), there exists \(I_0\in\widehat{A_0\mathcal{Q}_0}\cup\widehat{A_0\mathcal{P}_0}\) such that a forward characteristic of either family, issuing from \(I_0\), reaches \(I\) after \(i\) reflections at the walls. The characteristic estimates \eqref{Sec 3.4_16} imply
\[
\bar\partial^\pm c<-\frac{mc^\chi}{2}.
\]
Integrating along the successive characteristic segments, we obtain
\[
c(I)\leq
\left[c(I_0)^{1-\chi}
+\frac{m(\chi-1)\ell}{2}\right]^{-\frac{1}{\chi-1}},
\]
where $\ell$ denotes the cumulative length of these segments. Since each complete traversal between the walls has length at least $2f(0)$, $\ell$ tends to infinity as
$i$ increases. Thus, for sufficiently large $i$, we have
\[
c<c_g\qquad\text{in }\Omega_{i+1}.
\]
It follows from \eqref{Sec 3.6_1}, together with \eqref{Sec 3.4_15}, that
\begin{equation}\label{Sec 3.6_3}
    \bar\partial^+\alpha>0
\qquad\text{in }\Omega_{i+1}.
\end{equation}
On the other hand, combining \eqref{Sec 2.1_7} with \eqref{Sec 3.6_1} and \eqref{Sec 3.6_2}, we obtain
\begin{equation}\label{Sec 3.6_4}
\begin{split}
\bar\partial^+\alpha
&<c^{\chi-1}\tan\omega\left(
-\frac{(\kappa-1)\cos^2\omega\bar\partial^+c}{c^\chi}
+\frac{C_*|\delta_1|}{q_m^2}
+C_*|\delta_2|\mathcal J_M
\right)\\
&<\frac{c^\chi}{q\cos\omega}\left(
-\frac{(\kappa-1)\cos^2\omega\bar\partial^+c}{c^\chi}
+\frac{\varepsilon\mathcal M}{2}
\right)\\
&<\frac{c^\chi}{q\cos\omega}\left(
-\frac{(\kappa-1)\cos^2\omega\bar\partial^+c}{c^\chi}
+\frac{(\kappa-1)m}{4}
\right)\\
&<\frac{c^\chi}{q\cos\omega}\left(
-\frac{(\kappa-1)\cos^2\omega\bar\partial^+c}{c^\chi}
-\frac{(\kappa-1)\bar\partial^+c}{2c^\chi}
\right)\\
&<-\frac{3(\kappa_M-1)\bar\partial^+c}{q_m}
\qquad\text{in }\Omega_{i+1}.
\end{split}
\end{equation}
Integrating this inequality along the forward \(C^+\)-characteristic emanating from \(\mathcal{P}_i\), we obtain
\begin{equation*}
    \begin{split}
        \alpha
           &<\alpha(\mathcal{P}_i)+\frac{3(\kappa_M-1)}{q_m}
              \bigl(c(\mathcal{P}_i)-c\bigr)\\
           &<\alpha(\mathcal{P}_i)+\frac{1}{3}\arctan f'(x_{\mathcal{P}_0})\\
           &=-\arctan f'(x_{\mathcal{P}_i})+\omega(\mathcal{P}_i)
           +\frac{1}{3}\arctan f'(x_{\mathcal{P}_0})\\
           &<-\frac{1}{3}\arctan f'(x_{\mathcal{P}_0})<0.
    \end{split}
\end{equation*}
\begin{figure}
\begin{subfigure}{.5\textwidth}
  \centering
  \includegraphics[width=.55\linewidth]{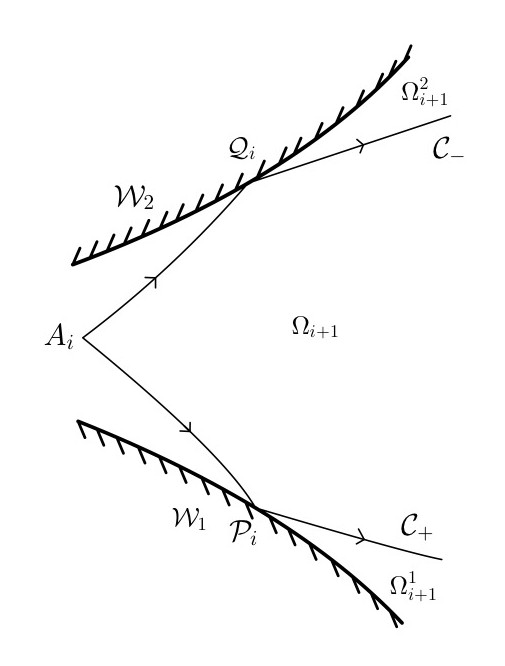}
\end{subfigure}%
\begin{subfigure}{.5\textwidth}
  \centering
  \includegraphics[width=.6\linewidth]{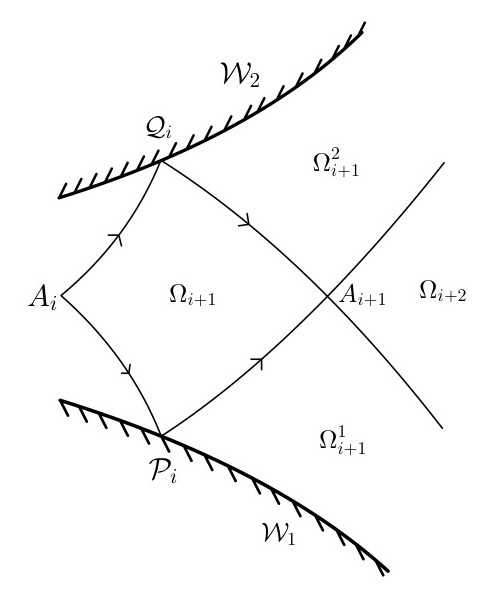}
\end{subfigure}
\caption{Configuration of the \(\mathcal{C}_+\) and \(\mathcal{C}_-\) characteristics within the duct.}
\label{figure8}
\end{figure}
The same reasoning applies to the forward \(\mathcal{C}_-\)-characteristic emanating from \(\mathcal{Q}_i\). Consequently, the forward \(\mathcal{C}_+\)-characteristic from \(\mathcal{P}_i\) and the forward \(\mathcal{C}_-\)-characteristic from \(\mathcal{Q}_i\) cannot meet, as depicted in Figure~\ref{figure8} (left). Hence, the existence of a further Goursat region \(\Omega_{i+2}\) is ruled out, contradicting the assumption of infinitely many such regions.

It follows that the construction terminates after finitely many reflections. The final configuration is determined by one of the following alternatives.

If, for some \(i\geq0\), the forward \(\mathcal{C}_+\)-characteristic issuing from \(\mathcal{P}_i\) and the forward \(\mathcal{C}_-\)-characteristic issuing from \(\mathcal{Q}_i\) remain disjoint (Figure~\ref{figure8} (left)), the entire
domain is covered by
\[
\Omega=
\left(\bigcup_{j=0}^{i+1}\Omega_j\right)
\cup
\left(\bigcup_{j=0}^{i+1}\Omega_j^2\right)
\cup
\left(\bigcup_{j=0}^{i+1}\Omega_j^1\right).
\]
The other possibility is that, for some $i\geq0$, both characteristic curves issuing from $A_{i+1}$, namely the forward $\mathcal C_+$- and $\mathcal C_-$-characteristics, do not intersect $\mathcal W_2$ and $\mathcal W_1$, respectively (Figure~\ref{figure8} (right)). In this situation, the covering takes the form
\[
\Omega=
\left(\bigcup_{j=0}^{i+2}\Omega_j\right)
\cup
\left(\bigcup_{j=0}^{i+1}\Omega_j^2\right)
\cup
\left(\bigcup_{j=0}^{i+1}\Omega_j^1\right).
\]

Thus, in either configuration, the flow throughout the duct is constructed by a finite sequence of Goursat and slip boundary value problems, yielding a global continuous and piecewise smooth solution.


\subsection{Vacuum regions adjacent to the walls}

We now investigate the possible formation of vacuum near the walls of the duct. From the characteristic relation \eqref{Sec 3.1_2}, we obtain
\begin{equation}\label{Sec 3.7_1}
    \begin{split}
        \bar\partial^0 c
&=\frac{1}{2\cos\omega}
\left(\bar\partial^-c+\bar\partial^+c\right)\\
&=\frac{1}{2\cos\omega}
\left(\bar\partial^-c-\bar\partial^+c
+2\bar\partial^+c\right)\\
&=\frac{1}{2\cos\omega}
\left(
\frac{2q}{\kappa}\bar\partial^0\theta
-\frac{2\mathcal J}{\kappa}\bar\partial^+s
+2\bar\partial^+c
\right)\\
&=\frac{1}{2\cos\omega}
\left(
\frac{2q}{\kappa}\bar\partial^0\theta+2X
\right)
<\frac{q\bar\partial^0\theta}{\kappa\cos\omega}
\qquad\text{on }\mathcal{W}_1.
    \end{split}
\end{equation}
Since $\bar\partial^0\mathcal B=0$,
$\bar\partial^0s=0$, $\bar\partial^0c<0$ and
$\bar\partial^0\theta\leq0$ along $\mathcal W_1$,
it follows that 
\begin{equation}\label{Sec 3.7_2}
\bar\partial^0c
<\frac{u_{\mathrm{in}}(f(0))\bar\partial^0\theta}{\kappa}
\leq\frac{u_{\mathrm{in}}(f(0))\bar\partial^0\theta}{\kappa_M}
\qquad\text{on }\mathcal W_1.
\end{equation}
Integrating the above inequality along \(\mathcal{W}_1\), we conclude that the condition
\[
\arctan f'_\infty>
\frac{\kappa_M c_{\mathrm{in}}(f(0))}
{u_{\mathrm{in}}(f(0))}.
\]
ensures the formation of vacuum on the lower wall. In particular, there exists \(x_V>0\) such that
\[
c(x_V,-f(x_V))=0.
\]
We next establish that any vacuum region arising in the duct must be attached to one of its walls, with the gas-vacuum interface necessarily forming a straight line.

For each \(x^* <x_V\), let \(y=y(x;x^* )\), \(x>x^* \), denote the \(C^+\)-characteristic curve emanating from \((x^* ,-f(x^* ))\). In view of \eqref{Sec 3.6_3} and \eqref{Sec 3.6_4}, for \(x^* \) sufficiently close to \(x_V\), we get \(c<c_g\) and
\[
-\frac{3(\kappa_M-1)}{q_m}\bar\partial^+c>\bar\partial^+\alpha>0
\]
along \(y=y(x;x^* )\), \(x>x^* \). Consequently, integrating along this characteristic gives
\[
\arctan y'(x;x^* )-\arctan y'(x^* ;x^* )
<
\frac{3(\kappa_M-1)}{q_m}
c(x^* ,-f(x^* )),
\qquad x>x^* .
\]
\begin{figure}
    \centering
    \includegraphics[width=0.5\linewidth]{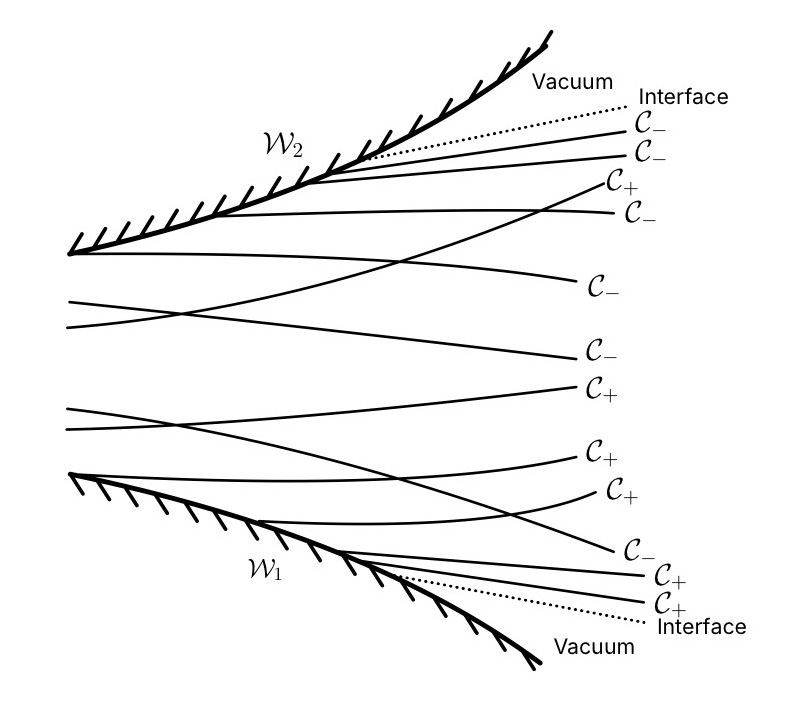}
    \caption{Formation of vacuum regions near the duct walls}
    \label{figure9}
\end{figure}
Furthermore, since
\[
c(x^*,-f(x^*))\longrightarrow 0
\]
and
\[
\arctan y'(x^*;x^*)
=-\arctan f'(x^*)+\omega(x^*,-f(x^*))
\longrightarrow -\arctan f'(x_V)
\]
as \(x^*\to x_V\), it follows that, for any \(X>x_V\),
\[
\lim_{x^*\to x_V}
\left\|
f(x_V)+y(x;x^*)+f'(x_V)(x-x_V)
\right\|_{C[x_V,X]}=0.
\]
Consequently, no gas flow can enter the region
\[
\left\{(x,y)\,\middle|\,
-f(x)<y<-f(x_V)-f'(x_V)(x-x_V),\quad x>x_V
\right\}.
\]
By symmetry, the same conclusion holds for the region
\[
\left\{(x,y)\,\middle|\,
f(x_V)+f'(x_V)(x-x_V)<y<f(x),\quad x>x_V
\right\}.
\]
This configuration is illustrated in Figure~\ref{figure9}.

On the other hand, Lemmas~\ref{lemma_3.4_1} and~\ref{lemma 3.5_1} imply that \(c>0\) in
\[
\left\{(x,y)\,\middle|\,-g(x)<y<g(x),\quad x>0\right\},
\]
where
\[
g(x)=
\begin{cases}
f(x), & 0<x<x_V,\\[1mm]
f(x_V)+f'(x_V)(x-x_V), & x\geq x_V.
\end{cases}
\]
This completes the proof of Theorem~\ref{mainresult}.


\section{Conclusions}\label{sec3}

In this article, we have investigated the global behavior of two-dimensional steady nonisentropic rotational supersonic flows in a semi-infinite divergent duct for a general equation of state. The analysis extends the study of global supersonic flows beyond the polytropic gas model and accounts for the dependence of the thermodynamic quantities on the general pressure law. A characteristic framework has been developed to examine the governing Euler equations, leading to suitable first- and second-order characteristic decompositions. These relations play a central role in establishing uniform a priori estimates for the derivatives of the flow variables, including in regions where the density approaches vacuum. Based on these estimates and the associated characteristic geometry, we establish the global existence of supersonic flow solutions under the prescribed inlet and wall boundary conditions. Furthermore, we obtain a sufficient criterion for vacuum formation and characterize the resulting vacuum configuration: whenever vacuum is present, it is adjacent to one of the duct walls and the interface separating the gas and vacuum regions is straight. The results demonstrate that the global analysis of nonisentropic rotational supersonic flows can be carried out within a more general thermodynamic framework.

The present analysis opens several directions for further investigation. An interesting extension would be to examine the influence of different non-ideal gas models on the global structure of supersonic flows, particularly when the pressure law exhibits non-convex behavior. Another possible direction is to investigate whether the characteristic framework developed here can be adapted to more general flow configurations, including asymmetric divergent ducts and different classes of inlet data. It would also be worthwhile to explore the applicability of these analytical techniques to more complex systems, such as magnetohydrodynamic flows with non-ideal equations of state. These problems may provide further insight into the role of thermodynamic properties in determining the global behavior and vacuum formation of multidimensional compressible flows.

\section*{Acknowledgements}
\textit{The first author acknowledges the financial support provided by the Indian Institute of Technology Kharagpur. The second author (TRS) expresses his gratitude towards ANRF, DST, Government of India (Ref. No. CRG/2022/006297) for its financial support through the core research grant.}


\end{document}